\documentclass[11pt]{article}
\usepackage[utf8]{inputenc}
\usepackage{amsmath,amsthm,amssymb}
\usepackage{amsfonts}
\usepackage{amsmath,amsthm,amssymb,amscd}
\usepackage{latexsym}
\usepackage{color}
\usepackage{graphicx}
\usepackage{mathrsfs}
\usepackage{hyperref}
\usepackage{cite}

\makeatletter \@addtoreset{equation}{section} \makeatother

\newtheorem{theorem}{Theorem}[section]

\newtheorem{proposition}{Proposition}[section]
\newtheorem{lemma}{Lemma}[section]
\newtheorem{remark}{Remark}[section]

\newcommand{\R}{\mathbb{R}}

\providecommand{\tr}{\operatorname{tr}}

\allowdisplaybreaks[4]
\author{}

\begin{document}

\title
{\bf Complete classification of solutions for spin-1 Bose-Einstein condensates in higher dimensions}

\date{}
\maketitle
\begin{center}
{\bf Juncheng Wei}
\footnote{Email addresses: wei@math.cuhk.edu.hk (Wei).}
{\bf Maoding Zhen}
\footnote{Email addresses: maodingzhen@163.com (Zhen).}
\end{center}
\begin{center}
\footnotesize {1 Department of Mathematics, Chinese University of Hong Kong, Shatin, NT,
			Hong Kong}\\
\footnotesize {2 School of Mathematics, Hefei University of Technology, Hefei, 230009, P. R. China}\\
\end{center}

\begin{abstract}
{As a continuation of our previous works
\cite{LLWZ23,LLWZ24,LLWZ26,LWWZ26}, we investigate
the classification of positive solutions to the
spin-1 Bose--Einstein condensate system in
$\mathbb R^d$ for $d=2,3$.
In contrast to the one-dimensional classification
in \cite{LWWZ26}, which relies essentially on
Hirota's bilinear method and an explicit determinant
representation under the assumption $c_0=c_1>0$,
we exploit the symmetric matrix structure of the
elliptic system through a common Schr\"odinger
potential and quotient identities.
This enables us to establish a complete classification
of positive solutions under the more general conditions
$c_1>0$ and $c_0+c_1>0$, without any a priori
symmetry assumptions.
More precisely, we prove that every strictly positive
three-component solution necessarily satisfies
$\lambda=0$ and admits a rank-one polarization
of the unique positive scalar cubic profile
up to translations.

Furthermore, for $c_0=c_1=c>0$, we obtain a complete
classification of all nonnegative finite-energy
solutions, including all semitrivial solutions.
In particular, the two outer components may admit
distinct centers of symmetry whenever the middle
component vanishes identically.
We further establish the classification of nonnegative
solutions with prescribed mass and magnetization.
In dimension two, exactly two positive masses are
admissible. The smaller mass admits the full range
of magnetizations, whereas twice this mass necessarily
corresponds to zero magnetization.
In dimension three, every positive mass admits the
full range of magnetizations, and the prescribed
constraints uniquely determine the frequencies of
the nontrivial components on each solution branch.
Finally, for $c_0>c_1>0$ and $\lambda=0$, we
characterize the constrained solutions with only
the middle component present and those with
synchronized outer components.

}\medskip

\medskip

\end{abstract}

\section{Introduction}
In the mean field theory, a physical state of a spin-1 BEC is described by three components of complex order parameter $\mathbf{\Phi}(x,t)=\big(\Phi_{1}(x,t),\Phi_{0}(x,t),\Phi_{-1}(x,t)\big)~(x\in\mathbb{R}^d, d=1,2,3)$ and the time evolution of the mean field dynamics is governed by\cite{KYU,HOT}
\begin{align}\label{eq9.1}
ih\partial_{t}\Phi_{j}(x,t)=\frac{\delta E}{\delta \Phi^{\ast}_{j}},
\end{align}
where $h$ is the Planck constant, $\Phi^{\ast}_{j}$ denotes the complex conjugate of $\Phi_{j}$. Here $E=E_{c_{0},c_{1}}(\mathbf{\Phi})$ is defined by
\begin{align}\label{eq9.2}
E_{c_{0},c_{1}}(\mathbf{\Phi})=\int_{\mathbb{R}^{d}}\bigg(\frac{h^{2}}{2m}|\nabla \mathbf{\Phi} |^{2}+V|\mathbf{\Phi} |^{2}-\frac{c_{0}}{2}n^{2}-\frac{c_{1}}{2}\big(|\mathbf{\Phi}^{\ast} F_{x}\mathbf{\Phi}|^{2}+|\mathbf{\Phi}^{\ast} F_{y}\mathbf{\Phi}|^{2}+|\mathbf{\Phi}^{\ast} F_{z}\mathbf{\Phi}|^{2}\big) \bigg)dx,
\end{align}
with $m$ the mass and $V$ the trapping potential. Here
$n=|{\Phi}_{1}|^{2}+|{\Phi}_{0}|^{2}+|{\Phi}_{-1}|^{2}$ and
$\mathbf{\Phi}^{\ast}(x,t)=\big({\Phi}^{\ast}_{1}(x,t),
{\Phi}^{\ast}_{0}(x,t),{\Phi}^{\ast}_{-1}(x,t)\big)$.
$c_{0}$ denotes the mean-field interaction and $c_{1}$ the spin-exchange interaction. $c_{0}$ and $c_{1}$ are both tunable in experiments. The mean-field interaction is attractive if
$c_{0}>0$ and repulsive if $c_{0}<0$. The BEC system is called ferromagnetic if $c_{1}>0$ and
antiferromagnetic if $c_{1}<0$. $F_{x},F_{y},F_{z}$ are the Pauli spinor matrices
\begin{equation*}
F_{x}=\frac{1}{\sqrt{2}}
\begin{pmatrix}
0&1&0\\
1&0&1\\
0&1&0\\
\end{pmatrix},
F_{y}=\frac{i}{\sqrt{2}}
\begin{pmatrix}
0&-1&0\\
1&0&-1\\
0&1&0\\
\end{pmatrix},
F_{z}=
\begin{pmatrix}
1&0&0\\
0&0&0\\
0&0&-1\\
\end{pmatrix}.
\end{equation*}\medskip
From \eqref{eq9.1}-\eqref{eq9.2}, in the dimensionless form and through an appropriate transformation, the spin-1 BEC can be described by the following coupled Gross-Pitaevskii system
\begin{equation}\label{eq9.4}
\left\{
\begin{aligned}
&-\Delta u_1+(\omega-\lambda)u_1
= (c_0+c_1)u_1^3+(c_0-c_1)u_1u_{-1}^2+(c_0+c_1)u_1u_0^2+c_1u_{-1}u_0^2,\\
&-\Delta u_0+\omega u_0
= c_0u_0^3+(c_0+c_1)(u_1^2+u_{-1}^2)u_0+2c_1u_1u_{-1}u_0,\\
&-\Delta u_{-1}+(\omega+\lambda)u_{-1}
= (c_0+c_1)u_{-1}^3+(c_0-c_1)u_{-1}u_1^2+(c_0+c_1)u_{-1}u_0^2+c_1u_1u_0^2,\\
\end{aligned}
\right.
\end{equation}
where $\omega=-\mu$ is the frequency and $\omega>0$, $\lambda$ the multiplier of the longitudinal magnetization.  Spinor Bose--Einstein condensates provide a highly controllable platform in
which superfluidity and magnetism coexist at the macroscopic quantum level.
Unlike a scalar condensate, whose order parameter is described by a single
complex field, a spin-$1$ condensate is represented by the three-component
spinor
$
\Phi=(\Phi_{1},\Phi_{0},\Phi_{-1})^{T},
$
corresponding to the Zeeman sublevels $m_F=1,0,-1$ of a fixed hyperfine
manifold. Optical confinement allows these internal spin degrees of freedom
to remain active, leading to magnetic ordering, coherent spin dynamics,
spin domains, topological defects, and multicomponent solitary waves
\cite{Higbie,Dan,Chang2025,Kurn,HOT,IMO,ohmi1998bose}.

For spin-1 BEC, the existence, asymptotic behavior and stability of solutions have been studied by many authors under certain conditions, see \cite{LLWZ23,AP} and the references therein.  Cao, Chern and Wei in \cite{CCW11} proved the existence of ground states for spin-1 BEC  by minimizing the corresponding energy in one-dimensional. Kong, Wang and Zhao \cite{AP} gave the existence and detailed asymptotic behavior of ground states for spin-1 BEC with harmonic trapping potentials in two-dimensional case. Recently, in \cite{LLWZ23,LLWZ24}, we developed an exhaustive analysis on standing waves with prescribed mass of physical states for spin-1 Bose-Einstein condensate in $\mathbb{R}^{3}$ and we give a complete description on ground states  of spin-1 Bose-Einstein condensates  with Ioffe-Pritchard magnetic field in $\mathbb{R}^{2}$ and $\mathbb{R}^{3}$. For numerical results on ground states and excited states of spin-1 BEC, we refer the reader to \cite{Higbie} and the reference therein.

For one dimension case, when $c_{1}=0,$  Guo, Luo and Wei \cite{Guo25} give a complete classification of solutions for  system \eqref{eq9.4}, by using Hirota's bilinearisation method and the associated integral system. Their results solved the open problem raised by [R. Frank, D. Gontier and M. Lewin, CMP, 2021], where the complete
classification and uniqueness results for the two coupled Schr\"{o}dinger system. For the case $c_1\neq0$, the problem becomes more difficult, one main reason is that the system \eqref{eq9.4} no longer possesses symmetry, which making it difficult to derive the associated integral system. Recently, we give the complete classification of the solutions for \eqref{eq9.4} in \cite{LWWZH26} when   $c_0=c_1$. Our proof uses non-standard Hirota's bilinear method, the determinant formula and the general left-uniqueness strategy.  However, this method does not apply to higher-dimensional cases. Most results concern ground state solutions and the characterization of the behavior of excited state solutions, and there are few classification results of the positive solutions. The question we would like to raise is: in the higher-dimensional case, can a complete classification be given for general finite-energy solutions of the autonomous system
\eqref{eq9.4}?

Sirakov's  uniqueness conjecture has a history of more than
20 years. In the one-dimensional case, by the ODE method, J.~Wei and
W.~Yao \cite{LCWF} proved this conjecture in the case
$\beta>\max\{\mu_{1},\mu_{2}\}$, but the higher-dimensional result had
remained unproved. Recently, Chen et al.\ in  \cite{CLWY}, using a
common-potential normalization, a weighted Pohozaev functional, a radial
flux identity, and an auxiliary quotient associated with the component
ratio, completely settled the Sirakov's equal-frequency uniqueness conjecture.

In our previous work \cite{LWWZH26}, jointly with
Luo and Wei, we established a complete classification
of solutions to the spin-1 Bose--Einstein condensate
system in $\mathbb R$ under the assumption
$c_0=c_1=c>0$.
The proof relies essentially on a nonstandard Hirota
bilinear method, an explicit determinant representation
and a uniqueness argument based on the asymptotic
behavior of solutions at $-\infty$.
However, these arguments depend heavily on the
one-dimensional structure of the system and do not
extend directly to higher dimensions. As a continuation of \cite{LWWZH26}, the present
paper is devoted to the classification of positive
and nonnegative solutions of \eqref{eq9.4} in
$\mathbb R^d$ for $d=2,3$.
A further difficulty in higher dimensions is the
absence of an explicit representation of solutions.
To overcome this difficulty, we exploit the symmetric
matrix structure of the system and develop an approach
based on the common Schr\"odinger potential,
integral identities and the uniqueness of positive
solutions to the corresponding scalar elliptic equation.
In particular, for strictly positive solutions, we
remove the equal-coupling assumption $c_0=c_1>0$
and establish a complete classification under the
more general conditions
$
c_1>0,\ c_0+c_1>0.
$
Furthermore, in the equal-coupling case, we obtain
a complete classification of nonnegative solutions,
including all semitrivial solutions.

Based on the above facts, this paper investigates the complete classification of solutions for the system \eqref{eq9.4} in higher dimensions. Denote
\begin{equation*}
U=\begin{pmatrix}u_1&u_0/\sqrt2\\ u_0/\sqrt2&u_{-1}\end{pmatrix},
\ \sigma_3=\begin{pmatrix}1&0\\0&-1\end{pmatrix}.
\end{equation*}
Then \eqref{eq9.4} is equivalent to
\begin{equation}\label{eq:matrixeq}
-\Delta U+\omega U-\tfrac{\lambda}{2}\big(\sigma_3U+U\sigma_3\big)=2c_1U^3+(c_0-c_1)\operatorname{tr}(U^2)\,U.
\end{equation}
Let $Q_d$ be the unique positive finite-energy solution of
\begin{equation*}
-\Delta Q_d+Q_d=Q_d^3\quad\text{in }\R^d,\  Q_d\in H^1(\R^d),\ Q_d>0.
\end{equation*}
From \cite{GNN,Kwong}, we know that the positive  solution of above equation is radial and unique up to translation. Let
\begin{equation*}
S_d:=\int_{\R^d}Q_d^2,\
P^{(\gamma)}_{\nu,a}(x):=\sqrt{\tfrac{\nu}{\gamma}}\,Q_d\big(\sqrt{\nu}(x-a)\big),\ \nu,\gamma>0,\ a\in\R^d.
\end{equation*}
It is easy to see that  $P^{(\gamma)}_{\nu,a}$ is the unique positive $H^1$ solution of
$-\Delta P+\nu P=\gamma P^3.$

In order to state the classification result for solutions under the constraint, we introduce the following notation.
\begin{equation*}
N(\mathbf{u}):=\int_{\R^d}(u_1^2+u_0^2+u_{-1}^2)\,dx,\
M(\mathbf{u}):=\int_{\R^d}(u_1^2-u_{-1}^2)\,dx.
\end{equation*}

Our main results are the following:
\begin{theorem}\label{The1}
Let $d\in\{2,3\}$, $c_1>0$, $c_0+c_1>0$, and $\omega>0$. If $\mathbf{u}\in H^1(\R^d)^3$ is a solution of \eqref{eq9.4} and
$u_1,u_0,u_{-1}>0$ on $\R^d$, then $\lambda=0$. Moreover, there exist a unique center $a\in\R^d$ and a unique angle
$\theta\in(0,\pi/2)$ such that
\begin{equation}\label{eq:rankone}
\begin{aligned}
u_1(x)&=q(x)\cos^2\theta,\ u_0(x)=\sqrt2\,q(x)\sin\theta\cos\theta,\ u_{-1}(x)=q(x)\sin^2\theta,
\end{aligned}
\end{equation}
where $q(x)=P^{(c_0+c_1)}_{\omega,a}(x).$ Conversely, each profile \eqref{eq:rankone} with
$\lambda=0$ solves \eqref{eq9.4} and has all components strictly positive.
\end{theorem}

\begin{remark}
Theorem~\ref{The1} gives a complete classification of positive solutions
and does not require \(c_0=c_1\). This is also the first complete
classification of positive  solutions for the higher-dimensional
spin-1 BEC. Methodologically, it is essentially different from the
one-dimensional case: we use a common-potential argument, an integrated
divergence identity, and scalar uniqueness to complete the classification.
\end{remark}
Theorem~\ref{The1} characterizes the complete classification of solutions
when all three components are strictly positive, but what happens when at
least one component vanishes identically?

We state the full nonnegative result at the algebraic point $c_0=c_1=c>0$. Set
\begin{equation*}
P_{\nu,a}:=P^{(2c)}_{\nu,a},\ Z_{\nu,a}:=P^{(c)}_{\nu,a}.
\end{equation*}Our main results on this aspect are following:
\begin{theorem}\label{The2}
Let \(d\in\{2,3\}\), \(c_0=c_1=c>0\), \(\omega>0\), and
\(\lambda\in\R\). Set \(\nu_+=\omega-\lambda\) and
\(\nu_-=\omega+\lambda\). A  nonnegative
\(\mathbf{u}=(u_1,u_0,u_{-1})\in H^1(\R^d)^3\) solves \eqref{eq9.4} if and
only if one of the following cases occurs:
\begin{enumerate}
\renewcommand{\labelenumi}{\textup{(\roman{enumi})}}
\item If three components positive,
      then \(\lambda=0\) and
      \[
      \mathbf{u}=P_{\omega,a}
      \bigl(\cos^2\theta,\sqrt{2}\sin\theta\cos\theta,\sin^2\theta\bigr),
      \ a\in\R^d,\ 0<\theta<\frac{\pi}{2}.
      \]

\item If only the middle component positive, then
      \[
      \mathbf{u}=(0,Z_{\omega,a},0),\ a\in\R^d,\ \text{for every} \ \lambda\in\R.
      \]

\item If only the \(+1\) component positive,
      then
      \[
      \mathbf{u}=(P_{\nu_+,a},0,0),\ a\in\R^d,\ \text{where}\ \nu_+>0.
      \]

\item If only the \(-1\) component positive, then
      \[
      \mathbf{u}=(0,0,P_{\nu_-,a}),\ a\in\R^d, \ \text{where}\ \nu_->0.
      \]

\item If \(+1\)  and \(-1\) component positive positive and the middle component zero, then
      \[
      \mathbf{u}=(P_{\nu_+,a_+},0,P_{\nu_-,a_-}),
      \ (a_+,a_-)\in\R^d\times\R^d, \ \text{where}\ \nu_->0, \ \nu_->0,
      \]
     and  the centers \(a_+\) and \(a_-\) may be chosen independently.

\item If three components both zero, then \(\mathbf{u}\equiv0\) for every \(\lambda\in\R\).
\end{enumerate}
\end{theorem}
\begin{remark}
At \(c_0=c_1=c>0\), Theorem \ref{The2} classifies  all componentwise nonnegative
finite-energy solutions, including every semitrivial support branch.
In particular, the two outer components may have independent centers
when the middle component vanishes. Theorem~\ref{The2} extends the strictly positive
classification of Theorem~\ref{The1} to all real, componentwise
nonnegative finite-energy solutions in dimensions two and three.
\end{remark}
Theorem~\ref{The1} requires each component to be strictly positive,
whereas Theorem~\ref{The2} only requires each component to be nonnegative,
and the classification does not require any radial symmetry assumption on \(\mathbf{u}\).
We next consider the case \(c_0>c_1>0\). At equal frequencies, $\lambda=0$, the positive
cross-coupling $c_0-c_1$ brings the outer pair into the uniqueness
regime of \cite{CLWY}. The following theorem shows that
the two positive outer profiles must then share the same center.
\begin{theorem}\label{thm:outer}
Let $d\in\{2,3\}$, $\omega>0$, $c_0>c_1>0$, $\lambda=0$. If $u_0\equiv0$ and $u_1,u_{-1}>0$ are finite-energy
solutions of \eqref{eq9.4}, then
\begin{equation}\label{eq:outerformula}
u_1(x)=u_{-1}(x)=P^{(2c_0)}_{\omega,a}(x).
\end{equation}
\end{theorem}
\begin{remark}
Theorem~\ref{thm:outer} identifies the positive outer-pair branch
at $c_0>c_1>0$ and $\lambda=0$ with the symmetric weak-coupling
system covered by \cite{CLWY}.
Denote $S_d=\int_{\mathbb R^d}Q_d^2$, it is easy to see that
\[
M=0,\
N=\frac{S_d}{c_0}\,\omega^{1-d/2},
\]
and $N=S_2/c_0$ and
$\omega=(S_3/(c_0N))^2$.
\end{remark}

The preceding theorems give a complete classification of solutions in the unconstrained case. In what follows, we give a complete classification of solutions in the constrained case, treating the dimensions separately.
\begin{theorem}\label{thm:constraints2d}
When $d=2$, $c_0=c_1=c>0$ and $C_2=S_2/(2c)$. For any $N>0$ and $M\in\R$,
$\lambda\in\R$ and $\omega>0$.
A  nonnegative solution of \eqref{eq9.4} with
$N(\mathbf{u})=N$ and $M(\mathbf{u})=M$ exists if and only if
\begin{equation}\label{eq:image2}
(N,M)\in\big\{(C_2,M):|M|\le C_2\big\}\cup\big\{(2C_2,0)\big\}.
\end{equation}
For each admissible pair, the following list covers all possible cases.
\begin{enumerate}
\renewcommand{\labelenumi}{\textup{(\roman{enumi})}}
\item If $N=C_2$ and $M=N$ (respectively $M=-N$), then  \[
      \mathbf{u}=(P_{\nu_+,a},0,0),\ a\in\R^d,\ \text{where}\ \nu_+>0.
      \]or \[
      \mathbf{u}=(0,0,P_{\nu_-,a}),\ a\in\R^d, \ \text{where}\ \nu_->0.
      \]

\item  If $N=C_2$ and $|M|<N$, then \eqref{eq:rankone} holds with
$\theta=\frac12\arccos(M/N)$, $\lambda=0$ and   $\omega>0$, $a\in\R^2$.

\item If $(N,M)=(2C_2,0)$, then
\[
\mathbf{u}=(0,Z_{\omega,a},0),
\]
with $\omega>0$ and $\lambda\in \mathbb{R}$, or
\[
\mathbf{u}=(P_{\nu_+,a_+},0,P_{\nu_-,a_-}),
\]
with $\nu_+,\nu_->0$ and independent $a_+,a_-\in\R^2$.

\item If $N=M=0$, then $\mathbf{u}\equiv0.$
\end{enumerate}
\end{theorem}
The two-dimensional result reflects the mass-critical identity
\(\|P^{(2c)}_{\nu,a}\|_2^2=C_2\), which leaves the occupied
frequency undetermined by the mass constraint. In dimension three,
the scalar mass instead varies strictly with the frequency:
$
\|P^{(2c)}_{\nu,a}\|_2^2=C_3\nu^{-1/2}.
$
This permits the occupied rates to be recovered from their component
masses and yields the following constrained classification.

\begin{theorem}\label{thm:constraints3d}
When $d=3$, $c_0=c_1=c>0$ and $C_3=S_3/(2c)$. For any $N>0$, $M\in\R$,
and  $\omega>0$, $\lambda\in\R$.
Define
\[
P_{m,a}(x)=\frac{C_3}{\sqrt{2c}\,m}
  Q\!\left(\frac{C_3}{m}(x-a)\right).
\]A nonnegative
solution of \eqref{eq9.4} with $N(\mathbf{u})=N$, $M(\mathbf{u})=M$ exists if and only if
\begin{equation}\label{eq:image3}
|M|\le N.
\end{equation}
For every admissible pair, the following list gives a complete enumeration of all cases.
\begin{enumerate}
\renewcommand{\labelenumi}{\textup{(\roman{enumi})}}
\item If $|M|<N$,  then
\[
\begin{pmatrix}u_1\\u_0\\u_{-1}\end{pmatrix}
=
P_{N,a}
\begin{pmatrix}
\dfrac{N+M}{2N}\\[2mm]
\dfrac{\sqrt{N^2-M^2}}{\sqrt{2}\,N}\\[2mm]
\dfrac{N-M}{2N}
\end{pmatrix},
\
(\omega,\lambda)=\left(\left(\frac{C_3}{N}\right)^2,0\right),
\ a\in\mathbb R^3.
\]
\item If $|M|<N$, set
\[
m_\pm=\frac{N\pm M}{2},
\
\nu_\pm=\left(\frac{C_3}{m_\pm}\right)^2
       =\left(\frac{2C_3}{N\pm M}\right)^2.
\]
Then
\[
(u_1,u_0,u_{-1})=(P_{m_+,a_+},0,P_{m_-,a_-}),
\
(\omega,\lambda)
=\left(\frac{\nu_++\nu_-}{2},\frac{\nu_--\nu_+}{2}\right),
\]
where $a_+,a_-\in\mathbb R^3$ are independent.
\item $M=0$, then
\[
(u_1,u_0,u_{-1})=(0,\sqrt{2}\,P_{N/2,a},0),
\
\omega=\left(\frac{2C_3}{N}\right)^2,
\
\lambda\in\mathbb R,\quad a\in\mathbb R^3.
\]
\item $M=\sigma N$ with $\sigma\in\{-1,1\}$, then
\[
(u_1,u_0,u_{-1})=
\begin{cases}
(P_{N,a},0,0), & \sigma=1,\\
(0,0,P_{N,a}), & \sigma=-1,
\end{cases}
\
\lambda=\sigma\left[\omega-\left(\frac{C_3}{N}\right)^2\right],
\ \omega>0,\quad a\in\mathbb R^3.
\]

\item If $N=M=0$, then $\mathbf{u}\equiv0$ for every $\omega>0$ and $\lambda\in\mathbb R$.

\end{enumerate}
\end{theorem}

Since \(m_3(\nu)=C_3\nu^{-1/2}\) is bijective, the occupied
rates are determined by their component masses. Nevertheless,
a prescribed \((N,M)\) need not determine the spin support.
The two-outer branch also permits independent spatial centers. Theorems~\ref{thm:constraints2d} and~\ref{thm:constraints3d}
describe the constraint fibres at \(c_0=c_1>0\).
For \(c_0>c_1>0\) and \(\lambda=0\),
Theorem~\ref{thm:outer} fixes the positive outer pair,
while the middle-only state remains a scalar profile.
On these two support classes,
\[
N=\frac{S_d}{c_0}\,\omega^{1-d/2},
\ M=0.
\]
Our main results on this aspect are following:
\begin{theorem}
\label{thm:outerconstraints}
Let $d\in\{2,3\}$, $c_0>c_1>0$, and $\lambda=0$. A
componentwise nonnegative, nonzero finite-energy solutions of \eqref{eq9.4}
that are either middle-only or have $u_0\equiv0$ and $u_1,u_{-1}>0$.
Both branches satisfy
\begin{equation}\label{eq:outermass}
N=\frac{S_d}{c_0}\,\omega^{1-d/2},\ M=0.
\end{equation}
Conversely, for every $\omega>0$ and the pair $(N,M)$ in
\eqref{eq:outermass}, both branches occur, and the complete list within
these two support classes is
\[
(0,P^{(c_0)}_{\omega,a},0),\
(P^{(2c_0)}_{\omega,a},0,P^{(2c_0)}_{\omega,a}),
\ a\in\R^d.
\]
Thus, when $\omega$ varies, their constraint image is the single pair
$(S_2/c_0,0)$ for $d=2$; for $d=3$ it is
$\{(N,0):N>0\}$, with $\omega=(S_3/(c_0N))^2$.
\end{theorem}
\begin{remark}
For $c_0=c_1=c>0$, Theorems~\ref{thm:constraints2d}
and~\ref{thm:constraints3d} classify all nonzero componentwise
nonnegative solutions with prescribed mass and magnetization.
The admissible pairs form the segment $N=C_2$, $|M|\le C_2$,
together with the isolated point $(2C_2,0)$ in dimension two,
and fill the region $N>0$, $|M|\le N$ in dimension three.
For $c_0>c_1>0$ and $\lambda=0$,
Theorem~\ref{thm:outerconstraints} shows that the middle-only
and positive two-outer states have distinct spin supports
yet identical total density and zero magnetization density
at the same frequency and center.
\end{remark}
Finally,  we  outline the proofs of
Theorems~\ref{The1}-Theorem \ref{thm:outerconstraints}. To prove Theorem~\ref{The1}, we decomposition of the
spinor matrix \(U\) into its scalar and traceless parts.

\medskip
\noindent\textbf{Step 1.}
Write
\[
U=
\begin{pmatrix}
u_1 & u_0/\sqrt2\\
u_0/\sqrt2 & u_{-1}
\end{pmatrix}
=tI+
\begin{pmatrix}
p&b\\ b&-p
\end{pmatrix},
\quad
t=\frac{u_1+u_{-1}}2,\quad
p=\frac{u_1-u_{-1}}2,\quad
b=\frac{u_0}{\sqrt2}.
\]
The two
independent entries \(p\) and \(b\) of the traceless part satisfy
equations with a common potential
\[
(-\Delta+V)p=\lambda t,
\
(-\Delta+V)b=0,
\]
where
\[
V=\omega-2(c_0+2c_1)t^2-2c_0(p^2+b^2).
\]

\medskip
\noindent\textbf{Step 2.}
Using $\Delta p=Vp-\lambda t$ and $\Delta b=Vb$, we have
\begin{align*}
\nabla\cdot(b\nabla p-p\nabla b)= b\Delta p-p\Delta b = b(Vp-\lambda t)-pVb = -\lambda tb.
\end{align*}

Take $\chi\in C_c^\infty(\mathbb R^d)$ with $0\leq\chi\leq1$ and
$\chi\equiv1$ on $B_1$, and set $\chi_R(x)=\chi(x/R)$.
Testing the divergence identity against $\chi_R$ gives
\[
\lambda\int_{\mathbb R^d}\chi_R tb\,dx
=\int_{\mathbb R^d}(b\nabla p-p\nabla b)\cdot\nabla\chi_R\,dx.
\]
Since $p,b\in H^1(\mathbb R^d)$, we have
\[
\left|\int_{\mathbb R^d}(b\nabla p-p\nabla b)\cdot\nabla\chi_R\,dx\right|
\leq \frac{\|\nabla\chi\|_\infty}{R}
\left(\|b\|_2\|\nabla p\|_2+\|p\|_2\|\nabla b\|_2\right)
\longrightarrow 0.
\]
By dominated convergence  theorem , we have
$
\lambda\int_{\mathbb R^d}tb\,dx=0.
$
The strict positivity of the spin components gives  $\lambda=0$.

\medskip
\noindent\textbf{Step 3.}
Since $\lambda=0$, the functions $p$ and $b$ solve the same
homogeneous equation. Set $w=p/b$. Then
\[
b^2\nabla w=b\nabla p-p\nabla b,
\
\nabla\cdot(b^2\nabla w)=0.
\]
Using $\chi_R^2w$ as a test function, we obtain
\[
\int_{\mathbb R^d}\chi_R^2b^2|\nabla w|^2\,dx
=-2\int_{\mathbb R^d}\chi_R w b^2
       \nabla w\cdot\nabla\chi_R\,dx.
\]
By  $b^2w^2=p^2$ and Cauchy--Schwarz inequality, we have
\[
\int_{B_R}b^2|\nabla w|^2\,dx
\leq 4\int_{\mathbb R^d}p^2|\nabla\chi_R|^2\,dx
\leq \frac{C}{R^2}\|p\|_{L^2(\mathbb R^d)}^2.
\]
Letting $R\to\infty$, we have   $\nabla w=0$, which implies that $p=\kappa b$
for some $\kappa\in\mathbb R$.

Let $s=\sqrt{1+\kappa^2}$, we obtain
\[
U(x)
=t(x)I+b(x)
\begin{pmatrix}
\kappa&1\\
1&-\kappa
\end{pmatrix}.
\]
The matrix multiplying $b(x)$ is independent of $x$ and has
eigenvalues $s$ and $-s$. Thus a single orthogonal matrix $O$
diagonalizes $U(x)$ for every $x$, with
\[
O^TU(x)O=\operatorname{diag}(q_+(x),q_-(x)),
\ q_\pm=t\pm sb.
\]
Finally, $q_+-q_-=2sb>0$ and $q_++q_-=2t>0$. It follows that
$q_+>|q_-|$ pointwise.

\medskip
\noindent\textbf{Step 4.}
Set $z=q_-/q_+$. The inequality $q_+>|q_-|$ implies that  $|z|<1$.
The two eigenvalue equations have the form
\[
-\Delta q_\pm+Vq_\pm=2c_1q_\pm^3,
\
V=\omega-(c_0-c_1)(q_+^2+q_-^2).
\]
Subtracting the equations after cross multiplication yields that
\begin{align*}
\nabla\cdot(q_+^2\nabla z)=q_+\Delta q_--q_-\Delta q_+=2c_1q_+q_-(q_+^2-q_-^2)=2c_1q_+^4z(1-z^2).
\end{align*}
Test above  identity with $\chi_R^2z$, where $\chi_R$ is the cutoff
used above. We can obtain that
\[
\int_{\mathbb R^d}q_+^2|\nabla(\chi_R z)|^2\,dx
+2c_1\int_{\mathbb R^d}\chi_R^2q_+^4z^2(1-z^2)\,dx
=\int_{\mathbb R^d}q_-^2|\nabla\chi_R|^2\,dx.
\]
Since $c_1>0$ and $\chi_R=1$ on $B_R$, we obtain
\[
0\leq 2c_1\int_{B_R}q_+^4z^2(1-z^2)\,dx
\leq \frac{C}{R^2}\|q_-\|_{L^2(\mathbb R^d)}^2
\longrightarrow 0.
\]
Thus $q_+^4z^2(1-z^2)=0$ almost everywhere. Because $q_+>0$ and
$|z|<1$, we have $z\equiv0$ and hence $q_-\equiv0$.

\medskip
\noindent\textbf{Step 5.}
Since $q_-\equiv0$, the spectral decomposition gives
\[
U=q_+\Pi,\ \Pi=vv^T,\ |v|=1,
\]
where $v$ is independent of $x$. The identity
$b=U_{12}=q_+v_1v_2>0$ allows us to choose
\[
v=(\cos\theta,\sin\theta)^T,
\ 0<\theta<\frac{\pi}{2}.
\]
Since $\Pi^2=\Pi$ and $\operatorname{tr}\Pi=1$, we have
\[
U^3=q_+^3\Pi,
\
\operatorname{tr}(U^2)U=q_+^3\Pi.
\]
Thus, for $\lambda=0$, we have
\[
-\Delta U+\omega U
-2c_1U^3-(c_0-c_1)\operatorname{tr}(U^2)U
=
\bigl[-\Delta q_++\omega q_+-(c_0+c_1)q_+^3\bigr]\Pi.
\]
In particular, $q_+$ solves
\[
-\Delta q_++\omega q_+=(c_0+c_1)q_+^3.
\]
Thus, there exist  $a\in\mathbb R^d$ such that
\[
q_+(x)=P_{\omega,a}^{(c_0+c_1)}(x)
=\sqrt{\frac{\omega}{c_0+c_1}}\,
Q_d\bigl(\sqrt{\omega}(x-a)\bigr).
\]
Since
$U=q_+vv^T$, we obtain that
\[
\begin{pmatrix}
u_1\\[1mm]u_0\\[1mm]u_{-1}
\end{pmatrix}
=
P_{\omega,a}^{(c_0+c_1)}
\begin{pmatrix}
\cos^2\theta\\[1mm]
\sqrt{2}\sin\theta\cos\theta\\[1mm]
\sin^2\theta
\end{pmatrix}.
\]
Conversely, for any $a\in\mathbb R^d$ and
$0<\theta<\pi/2$, the scalar equation makes the matrix residual
above vanish. Hence the displayed profile solves the original
system.

To prove Theorem~\ref{The2}. Write \(u_\pm=u_{\pm1}\) and \(\nu_\pm=\omega\mp\lambda\).

\medskip
\noindent\textbf{Step 1.}
Set \(M=1+\omega+|\lambda|\). Since \(c_0=c_1=c>0\) and \(u_j\ge0\), then $(-\Delta+M)u_j\ge0.$ Strong maximum principle implies that
\[
u_j\equiv0\ \text{or}\ u_j>0\ \text{in }\mathbb R^d,
\ j\in\{+,0,-\}.
\]

\medskip
\noindent\textbf{Step 2.}
If $u_0>0$, then the spin-exchange term gives $u_\pm\equiv0.$ So $c\,u_0^2u_\mp\equiv0,$ which implies that  $u_\mp\equiv0.$ Thus, by  Theorem~\ref{The1} and Proposition~\ref{prop:scalar}, we have
 $\mathbf{u}\ \text{is given by }\eqref{eq:rankone}$ or $u_0=P^{(c)}_{\omega,a}$.

\medskip
\noindent\textbf{Step 3.} If $u_0\equiv0$, then
$
-\Delta u_\pm+\nu_\pm u_\pm=2c\,u_\pm^3.
$
Proposition~\ref{prop:scalar} gives that
$
u_\pm\equiv0
\ \text{or}\
\nu_\pm>0,\ u_\pm=P^{(2c)}_{\nu_\pm,a_\pm}.
$
When both components are present, their centers \(a_+,a_-\in\mathbb R^d\)
are independent.

\medskip
\noindent\textbf{Step 4.}

Let \(I(u)=\{j\in\{+,0,-\}:u_j\not\equiv0\}\).
By Step~2, we have $u_0>0$, which implies that
\[
I(u)\in\bigl\{\{+,0,-\},\{0\}\bigr\}.
\]
By Step~3, we have $u_0\equiv0$, which implies that
\[
I(u)\in\bigl\{\{+\},\{-\},\{+,-\},\varnothing\bigr\}.
\]
Thus the six families are pairwise disjoint and exhaust all
nonnegative solutions. Conversely, direct substitution shows that
each listed profile satisfies \eqref{eq9.4}.

For Theorem~\ref{thm:outer}, assume \(c_0>c_1>0\), \(u_0\equiv0\),
and \(\lambda=0\).

\medskip
\noindent\textbf{Step 1.} Set \(u_\pm=u_{\pm1}\) and
\[
\alpha=c_0+c_1,\ \beta=c_0-c_1,\
0<\beta<\alpha,\ \alpha+\beta=2c_0.
\]
Since \(u_0\equiv0\) and \(\lambda=0\), then
\[
-\Delta u_\pm+\omega u_\pm
=\alpha u_\pm^3+\beta u_\pm u_\mp^2.
\]
Writing \(v_\pm(y)=\omega^{-1/2}u_\pm(y/\sqrt{\omega})\), we obtain
\[
-\Delta v_\pm+v_\pm
=\alpha v_\pm^3+\beta v_\pm v_\mp^2,
\ v_\pm>0,\ v_\pm\in H^1(\mathbb R^d).
\]

\medskip
\noindent\textbf{Step 2.} Let \(-\Delta Q_d+Q_d=Q_d^3\) and set
$
A=(\alpha+\beta)^{-1/2}=(2c_0)^{-1/2}.
$
Then
\[
(-\Delta+1)(AQ_d)
=AQ_d^3
=(\alpha+\beta)(AQ_d)^3.
\]
Thus \((AQ_d,AQ_d)\) solves the normalized system.

\medskip
\noindent\textbf{Step 3.} Since \(d\in\{2,3\}\) and \(0<\beta<\alpha\),
\cite[Corollary~1.3]{CLWY} with \(\mu_1=\mu_2=\alpha\) yields
\[
v_+(y)=v_-(y)=A Q_d(y-y_0)
\ \text{for some }y_0\in\mathbb R^d.
\]

\medskip
\noindent\textbf{Step 4.} Set \(a=y_0/\sqrt{\omega}\). Then
\[
u_\pm(x)
=\sqrt{\omega}\,v_\pm(\sqrt{\omega}\,x)
=\sqrt{\frac{\omega}{2c_0}}\,
  Q_d\bigl(\sqrt{\omega}(x-a)\bigr)
=P_{\omega,a}^{(2c_0)}(x).
\]
Conversely, for \(P=P_{\omega,a}^{(2c_0)}\), we have
$
(-\Delta+\omega)P=2c_0P^3=\alpha P^3+\beta P^3.
$

Finally, we outline of the proof of
Theorems~\ref{thm:constraints2d}--\ref{thm:outerconstraints}.

\medskip
\noindent\textbf{Step 1.} Set \(S_d=\|Q_d\|_2^2\). For \(\nu,\gamma>0\), the change of variables
\(y=\sqrt{\nu}(x-a)\) gives
\[
\bigl\|P_{\nu,a}^{(\gamma)}\bigr\|_2^2
=\frac{\nu}{\gamma}
  \int_{\mathbb R^d}Q_d^2\bigl(\sqrt{\nu}(x-a)\bigr)\,dx
=\frac{S_d}{\gamma}\,\nu^{1-d/2}.
\]
Write \(n_\pm=\|u_{\pm1}\|_2^2\) and \(n_0=\|u_0\|_2^2\). Then
\[
N=n_++n_0+n_-,
\ M=n_+-n_-,
\ N\pm M=2n_\pm+n_0\ge0.
\]
In particular, \(|M|\le N\), and \(N=0\) if and only if \(u\equiv0\).

\medskip
\noindent\textbf{Step 2.} For \(c_0=c_1=c>0\), put
\[
C_d=\frac{S_d}{2c},\
m_d(\nu)=C_d\nu^{1-d/2},\
\nu_\pm=\omega\mp\lambda.
\]
On the rank-one branch, \(\lambda=0\) and
\[
(n_+,n_0,n_-)
=m_d(\omega)
 \bigl(\cos^4\theta,\,
       2\sin^2\theta\cos^2\theta,\,
       \sin^4\theta\bigr).
\]
Consequently,
\[
\begin{aligned}
N&=m_d(\omega)(\cos^2\theta+\sin^2\theta)^2
  =m_d(\omega),\\
M&=m_d(\omega)(\cos^4\theta-\sin^4\theta)
  =N\cos(2\theta).
\end{aligned}
\]
Thus \(0<\theta<\pi/2\) is equivalent to \(|M|<N\), with
\(\theta=\tfrac12\arccos(M/N)\).

\medskip
\noindent\textbf{Step 3.} Since \(m_2(\nu)=C_2\) for every \(\nu>0\), Theorem~\ref{The2} implies that:
(i) For the rank-one branch, then
\[
N=C_2,\ M=C_2\cos(2\theta),\
0<\theta<\frac{\pi}{2}.
\]
So \(M\in(-C_2,C_2)\). For the single-outer branches, then
\[
(N,M)=(C_2,C_2)\ \text{or}\ (N,M)=(C_2,-C_2).
\]
For the middle-only branch, then
\[
N=\frac{S_2}{c}=2C_2,\  M=0.
\]
For the two-outer branch, \(n_+=n_-=C_2\), then
\[
N=n_++n_-=2C_2,\ M=n_+-n_-=0.
\]
Hence
\[
\bigl(\{C_2\}\times[-C_2,C_2]\bigr)\cup\{(2C_2,0)\}.
\]

\medskip
\noindent\textbf{Step 4.}
Since
\[
m_3(\nu)=\frac{C_3}{\sqrt{\nu}},
\
m_3^{-1}(s)=\left(\frac{C_3}{s}\right)^2,\ s>0.
\]
For \(|M|<N\), Step~2 gives the rank-one parameters with
\[
\omega=\left(\frac{C_3}{N}\right)^2,\
\lambda=0,\
\theta=\frac12\arccos(M/N).
\]
On the two-outer branch, \(n_0=0\), so $n_\pm=\frac{N\pm M}{2},$ which implies that
\[
\nu_\pm=\left(\frac{2C_3}{N\pm M}\right)^2,\
\omega=\frac{\nu_++\nu_-}{2},\
\lambda=\frac{\nu_--\nu_+}{2}.
\]
The centers \(a_+,a_-\in\mathbb R^3\) are independent.

On the middle-only branch, \(M=0\), and the prescribed mass \(N>0\)
uniquely determines the frequency \(\omega=(2C_3/N)^2\).
The multiplier \(\lambda\in\mathbb R\) remains arbitrary.
At the endpoints, we have
\[
n_\mp=n_0=0,\ n_\pm=N,\
\nu_\pm=\left(\frac{C_3}{N}\right)^2.
\]
Thus every pair \(N>0,\ |M|\le N\) is attained, and
Theorem~\ref{The2} exhausts the corresponding profiles.

\medskip
\noindent\textbf{Step 5.} Let \(c_0>c_1>0\) and \(\lambda=0\).
Proposition~\ref{prop:scalar} and Theorem~\ref{thm:outer}
implies that
\[
(0,P_{\omega,a}^{(c_0)},0),
\
(P_{\omega,a}^{(2c_0)},0,P_{\omega,a}^{(2c_0)}).
\]
Both have \(M=0\) and
\[
\bigl\|P_{\omega,a}^{(c_0)}\bigr\|_2^2
=2\bigl\|P_{\omega,a}^{(2c_0)}\bigr\|_2^2
=\frac{S_d}{c_0}\,\omega^{1-d/2}.
\]
Hence, on both branches,
\[
 (N,M)=\left(\frac{S_2}{c_0},0\right)
\ \text{for every }\omega>0,\  d=2,
\]
\[
 (N,M)=(N,0),\  N>0,\
\omega=\left(\frac{S_3}{c_0N}\right)^2,\ d=3.
\]

The paper is organized as follows. Section~\ref{S1} gives the elliptic and scalar preliminaries. Sections~\ref{S2}, \ref{S3}, and \ref{S4} prove Theorems~\ref{The1}, \ref{The2}, and \ref{thm:outer}, respectively. Section~\ref{sec:mass} proves Theorems~\ref{thm:constraints2d}--\ref{thm:outerconstraints}.

\providecommand{\dd}{\,\mathrm{d}}
\providecommand{\tr}{\operatorname{tr}}
\providecommand{\diag}{\operatorname{diag}}
\providecommand{\eps}{\varepsilon}

\section{Preliminaries}
\label{S1}

The flux and quotient identities used below must be integrated over
\(\mathbb R^d\), although the solutions are only assumed to have finite
energy. We therefore introduce cutoffs \(\chi_R\) satisfying
\[
\operatorname{supp}\nabla\chi_R\subset B_{2R}\setminus B_R,
\ \
\|\nabla\chi_R\|_{L^\infty}=O(R^{-1}).
\]
The following lemma shows that the associated boundary errors vanish
as \(R\to\infty\), thereby justifying the global integrations by parts.
\begin{lemma}\label{lem:cutoff}
Choose $\varphi\in C_c^\infty(\R)$ with $0\le\varphi\le1$, $\varphi=1$ on $[0,1]$, $\varphi=0$ on $[2,\infty)$ and $|\varphi'|\le2$, and
set $\chi_R(x)=\varphi(|x|/R)$. Then $0\le\chi_R\le1$, $\chi_R=1$ on $B_R$, $\chi_R=0$ outside $B_{2R}$, and
\[
|\nabla\chi_R(x)|=\frac1R\big|\varphi'(|x|/R)\big|\le\frac2R.
\] Here and below $C>0$ is an absolute constant that may change from line to line. If $f,g\in H^1(\R^d)$, then
\begin{equation}\label{eq:cut1}
\Big|\int_{\R^d}2\chi_R f\,\nabla g\cdot\nabla\chi_R\Big|\le \frac{C}{R}\,\|f\|_{L^2(B_{2R}\setminus B_R)}\|\nabla g\|_{L^2(B_{2R}\setminus B_R)}\longrightarrow0.
\end{equation}
Also
\begin{equation}\label{eq:cut2}
\int_{\R^d}f^2|\nabla\chi_R|^2\le CR^{-2}\int_{B_{2R}\setminus B_R}f^2\to0.
\end{equation}
\end{lemma}

\begin{proof}
Set \(A_R:=B_{2R}\setminus B_R\), we have
\[
0\le\chi_R\le1,\
\|\nabla\chi_R\|_{L^\infty}\le \frac{C}{R},\ \operatorname{supp}\nabla\chi_R\subset A_R.
\]
Since \(A_R\subset\{|x|>R\}\) and \(f,g\in H^1(\R^d)\), we have
\[
\
\|\nabla g\|_{L^2(A_R)}\longrightarrow0,\ \|f\|_{L^2(A_R)}\le
\|f\|_{L^2(\{|x|>R\})}\longrightarrow0.
\]
By Cauchy--Schwarz inequality on \(A_R\), we obtain
\[
\begin{aligned}
\left|
\int_{\R^d}2\chi_R f\,\nabla g\cdot\nabla\chi_R
\right|
&\le 2\int_{A_R}|f|\,|\nabla g|\,|\nabla\chi_R|\le \frac{2C}{R}
   \|f\|_{L^2(A_R)}
   \|\nabla g\|_{L^2(A_R)}
 \longrightarrow0.
\end{aligned}
\]
Similarly,
\[
0\le
\int_{\R^d}f^2|\nabla\chi_R|^2
\le \frac{C^2}{R^2}\int_{A_R}f^2
\le \frac{C^2}{R^2}
   \|f\|_{L^2(\{|x|>R\})}^2
\longrightarrow0.
\]
Finally, since \(\nabla f\cdot\nabla g\in L^1(\R^d)\), by dominated
convergence theorem, we have
\[
\int_{\R^d}\chi_R^2\nabla f\cdot\nabla g
\longrightarrow
\int_{\R^d}\nabla f\cdot\nabla g.
\]
\end{proof}
Next, we  collects the remaining analytic properties used in the classification.
\begin{lemma}
\label{lem:reg}
Let \(d\in\{2,3\}\) and
\(\mathbf{u}=(u_1,u_0,u_{-1})\in H^1(\R^d)^3\) be a solution of
\eqref{eq9.4}. Then the following assertions hold.

\begin{enumerate}
\renewcommand{\labelenumi}{\textup{(\roman{enumi})}}
\item For every \(2\le p<\infty\),
\[
\mathbf{u}\in W^{2,p}(\R^d)^3\cap C^\infty(\R^d)^3,
\
\lim_{R\to\infty}\sup_{|x|\ge R}|u_j(x)|=0
\ (j=1,0,-1).
\]

\item Let \(h_1,\ldots,h_m\in L^1(\R^d)\) be any finite family
of nonnegative functions. There exists a sequence \(r_n\to\infty\)
such that
\begin{equation}\label{eq:common-boundary-radii}
r_n\int_{\partial B_{r_n}}h_\ell\,d\sigma
\longrightarrow0
\ (1\le\ell\le m).
\end{equation}
In particular, the same sequence may be chosen for
\[
h_1=|\mathbf{u}|^2,\
h_2=|\nabla \mathbf{u}|^2,\
h_3=|\mathbf{u}|^4.
\]

\item Suppose \(h\in C^2(\R^d)\), \(h\ge0\), satisfies
\[
-\Delta h+a(x)h=F(x)\ge0
\ \text{in }\R^d,
\ a\in L^\infty(\R^d).
\]
Then either \(h\equiv0\) or \(h(x)>0\) for every \(x\in\R^d\).
\end{enumerate}
\end{lemma}

\begin{proof}
Since
\[
(-\Delta+1)u_j=G_j:=P_j(u)+a_j u_j,
\]
where \(P_j\) is a homogeneous cubic polynomial. Specifically,
\begin{equation}\label{eq:cubic-growth}
|G_j(x)|\le C\bigl(|u(x)|+|u(x)|^3\bigr).
\end{equation}
By Sobolev embedding theorem, we have
\(H^1(\R^d)\hookrightarrow L^6(\R^d)\). H\"older's inequality yields that
\[
\|u_{j_1}u_{j_2}u_{j_3}\|_{L^2}
\le
\|u_{j_1}\|_{L^6}
\|u_{j_2}\|_{L^6}
\|u_{j_3}\|_{L^6}.
\]
Thus  $G_j\in L^2 (\mathbb{R}^{d})$.
The global estimate for \(-\Delta+1\) implies that
\[
\|u_j\|_{H^2(\R^d)}
\le C\|G_j\|_{L^2(\R^d)}<\infty.
\]
Taking Fourier transforms of the distributional equation gives that
\[
 (1+|\xi|^2)\widehat{u_j}(\xi)=\widehat{G_j}(\xi)
 \ \text{for almost every }\xi\in\R^d.
\]
Plancherel's theorem  yields that
\[
 \int_{\R^d}(1+|\xi|^2)^2|\widehat{u_j}(\xi)|^2\,\dd\xi
 =
 \int_{\R^d}|\widehat{G_j}(\xi)|^2\,\dd\xi<\infty.
\]
As \(d\le3\), the embedding \(H^2(\R^d)\hookrightarrow
L^\infty(\R^d)\) gives that \(\mathbf{u}\in L^2\cap L^\infty\).
Since
\[
\|u_j\|_{L^p}^p
=\int_{\R^d}|u_j|^{p-2}|u_j|^2
\le
\|u_j\|_{L^\infty}^{p-2}\|u_j\|_{L^2}^2\ \text{for every } \ p\ge2.
\]
Hence \(u\in L^p\) for all \(2\le p<\infty\). Applying
\eqref{eq:cubic-growth} with \(u\in L^p\cap L^{3p}\), we obtain
\[
\|G_j\|_{L^p}
\le C_p\bigl(\|u\|_{L^p}+\|u\|_{L^{3p}}^3\bigr)<\infty.
\]
Global \(L^p\) elliptic regularity implies that
\[
\|u_j\|_{W^{2,p}(\R^d)}
\le C_p\|G_j\|_{L^p(\R^d)}
\ (2\le p<\infty).
\]
For $p>d$, by Morrey's embedding theorem,
\[
W^{2,p}(\mathbb R^d)
\hookrightarrow C^{1,\alpha}(\mathbb R^d),
\qquad \alpha=1-\frac{d}{p}\in(0,1).
\]
Consequently,
\[
u_j\in C^{1,\alpha}(\mathbb R^d).
\]
Since $G_j$ is a polynomial in the components of
$\mathbf u$,  for any $k\in\mathbb N$, we have $\mathbf u\in C_{\rm loc}^{k,\alpha}(\mathbb R^d),$ which implies that $G_j\in C_{\rm loc}^{k,\alpha}(\mathbb R^d).$
By the interior Schauder estimates, for any
$x_0\in\mathbb R^d$, we have
\[
\|u_j\|_{C^{k+2,\alpha}(B_1(x_0))}
\leq C_k\left(
\|u_j\|_{L^\infty(B_2(x_0))}
+\|G_j\|_{C^{k,\alpha}(B_2(x_0))}
\right),
\]
where $C_k>0$ is independent of $x_0$.
It follows that $\mathbf u\in C_{\rm loc}^{k,\alpha}(\mathbb R^d),$ which implies that $\mathbf u\in C_{\rm loc}^{k+2,\alpha}(\mathbb R^d).$
An elliptic bootstrap argument yields
\[
u_j\in\bigcap_{k\geq1}
C_{\rm loc}^{k,\alpha}(\mathbb R^d)
=C^\infty(\mathbb R^d).
\]
We claim that
\[
\lim_{|x|\to+\infty}u_j(x)=0.
\]
Suppose, by contradiction, that there exist $\delta>0$
and a sequence $\{x_n\}\subset\mathbb R^d$ such that
\[
|x_n|\to+\infty,\
|u_j(x_n)|\geq\delta,\ \forall\,n\in\mathbb N.
\]
Since $\|\nabla u_j\|_{L^\infty(\mathbb R^d)}<+\infty$,
taking
\[
r=\frac{\delta}{2(1+\|\nabla u_j\|_{L^\infty})}>0,
\]
for any $x\in B_r(x_n)$, we obtain
\begin{align*}
|u_j(x)|
&\geq |u_j(x_n)|-|u_j(x)-u_j(x_n)|\geq\delta-\|\nabla u_j\|_{L^\infty}|x-x_n|\geq\delta-r\|\nabla u_j\|_{L^\infty}\geq\frac{\delta}{2}.
\end{align*}
Passing to a subsequence if necessary, we may assume that
$
|x_n-x_m|>2r,\ \forall\,n\neq m,
$
so that
\[
B_r(x_n)\cap B_r(x_m)=\emptyset,\ n\neq m.
\]
Consequently,
\begin{align*}
+\infty>\|u_j\|_{L^2(\mathbb R^d)}^2
&\geq\sum_{n=1}^{\infty}
\int_{B_r(x_n)}|u_j(x)|^2\,dx\geq\frac{\delta^2}{4}
\sum_{n=1}^{\infty}|B_r(x_n)|=\frac{\delta^2}{4}|B_r(0)|
\sum_{n=1}^{\infty}1=+\infty,
\end{align*}
a contradiction. Hence
$
u_j(x)\to0\ \text{as }|x|\to+\infty.
$
This completes the proof of the first assertion. Set
$
H(x):=\sum_{\ell=1}^m h_\ell(x).
$
Since $h_\ell\geq0$ and $h_\ell\in L^1(\mathbb R^d)$,
we have
\[
H\geq0,\
\|H\|_{L^1(\mathbb R^d)}
=\sum_{\ell=1}^m\|h_\ell\|_{L^1(\mathbb R^d)}
<+\infty.
\]
For $R>0$, let
$
\varepsilon_R
:=\int_{B_{2R}\setminus B_R}H(x)\,dx.
$
Then
\[
0\leq\varepsilon_R
\leq\int_{\mathbb R^d\setminus B_R}H(x)\,dx
\longrightarrow0
\ \text{as }R\to+\infty.
\]
By the coarea formula, we have
\begin{align*}
\int_R^{2R}
\left(\int_{\partial B_r}H(x)\,d\sigma\right)dr
&=\int_{B_{2R}\setminus B_R}H(x)\,dx=\varepsilon_R.
\end{align*}
Consequently, there exists $r_R\in[R,2R]$ such that
\[
\int_{\partial B_{r_R}}H(x)\,d\sigma
\leq\frac1R\int_R^{2R}
\left(\int_{\partial B_r}H(x)\,d\sigma\right)dr
=\frac{\varepsilon_R}{R}.
\]
It follows that
\begin{align*}
0
&\leq\max_{1\leq\ell\leq m}
r_R\int_{\partial B_{r_R}}h_\ell(x)\,d\sigma\leq r_R\sum_{\ell=1}^m
\int_{\partial B_{r_R}}h_\ell(x)\,d\sigma=r_R\int_{\partial B_{r_R}}H(x)\,d\sigma\leq\frac{r_R}{R}\varepsilon_R
\leq2\varepsilon_R\longrightarrow0
\end{align*}
as $R\to+\infty$. In particular,
$
\lim_{R\to+\infty}
r_R\int_{\partial B_{r_R}}h_\ell(x)\,d\sigma=0,
\ \ell=1,\ldots,m.
$
Since $\mathbf u\in H^1(\mathbb R^d)^3$, by the
Sobolev embedding theorem, we get
\begin{align*}
\int_{\mathbb R^d}
\big(|\nabla\mathbf u|^2+|\mathbf u|^2\big)\,dx
&=\|\mathbf u\|_{H^1}^2<+\infty,\
\int_{\mathbb R^d}|\mathbf u|^4\,dx=\|\mathbf u\|_{L^4}^4
\leq C\|\mathbf u\|_{H^1}^4<+\infty.
\end{align*}
Hence
$
|\mathbf u|^2,\ |\nabla\mathbf u|^2,\
|\mathbf u|^4\in L^1(\mathbb R^d).
$
Applying the above argument, we obtain
\[
\lim_{R\to+\infty}r_R
\int_{\partial B_{r_R}}
\big(|\nabla\mathbf u|^2+|\mathbf u|^2
+|\mathbf u|^4\big)\,d\sigma=0.
\]
Finally, choosing $K\geq\|a^-\|_{L^\infty}$, we have
\[
\begin{cases}
-\Delta h+(a+K)h=F+Kh\geq0
&\text{in }\mathbb R^d,\\
h\geq0,\quad a+K\geq0
&\text{in }\mathbb R^d.
\end{cases}
\]
Suppose that $h(x_0)=0$ for some $x_0\in\mathbb R^d$.
Then, for any $R>0$, we have
$
0=h(x_0)=\min_{x\in B_R(x_0)}h(x).
$
By the strong maximum principle, we get
$
h\equiv0\ \text{in }B_R(x_0).
$
Since $R>0$ is arbitrary, we conclude that
\[
h\equiv0\ \text{in }\mathbb R^d
\ \text{or}\
h>0\quad\text{in }\mathbb R^d.
\]
This completes the proof.
\end{proof}
The matrix reduction and the boundary-support analysis below lead
to scalar equations of the form
\[
-\Delta q+\nu q=\gamma q^3,
\ q\ge0,\ q\in H^1(\R^d),\ \gamma>0.
\]
The following proposition shows that necessarily
\(\nu>0\) and that \(q\) is the unique positive scalar profile up to
translation. It supplies the building block for each classified
spinor branch.

\begin{proposition}\label{prop:scalar}
Let $d\in\{2,3\}$, $\gamma>0$, and $\nu\in\R$. If $q\in H^1(\R^d)$ is a nonzero nonnegative weak solution of
\begin{equation}\label{eq:scalareq}
-\Delta q+\nu q=\gamma q^3\ \text{in }\R^d,
\end{equation}
then $\nu>0$ and for exactly one center $a\in\R^d$, $q=P^{(\gamma)}_{\nu,a}$. Conversely, each $P^{(\gamma)}_{\nu,a}$
is a positive finite-energy solution.
\end{proposition}

\begin{proof}
Since
\[
(-\Delta+1)q=\gamma q^3+(1-\nu)q.
\]
Lemma~\ref{lem:reg} shows that
\(q\in C^\infty(\R^d)\cap L^\infty(\R^d)\) and
\(q(x)\to0\) as \(|x|\to\infty\). Moreover,
\[
-\Delta q+\bigl(\nu-\gamma q^2\bigr)q=0,
\
\nu-\gamma q^2\in L^\infty(\R^d).
\]
Since \(q\ge0\) and \(q\not\equiv0\),  Lemma~\ref{lem:reg} also shows that
$
q(x)>0\ \text{for every }x\in\R^d.
$
Set
\[
K_q:=\int_{\R^d}|\nabla q|^2\dd x,\
L_q:=\int_{\R^d}q^2\dd x,\
P_q:=\int_{\R^d}q^4\dd x.
\]
Since \(q\in H^1(\R^d)\) and
\(H^1(\R^d)\hookrightarrow L^4(\R^d)\), the above three quantities are finite.
Let \(\chi_R\) be the cutoff in Lemma~\ref{lem:cutoff}.
Testing \eqref{eq:scalareq} with \(\chi_R^2q\) gives that
\[
\int_{\R^d}\chi_R^2
 \bigl(|\nabla q|^2+\nu q^2-\gamma q^4\bigr)\dd x
=
-2\int_{\R^d}
 \chi_R q\,\nabla q\cdot\nabla\chi_R\dd x.
\]
By Lemma~\ref{lem:cutoff}, we know that the right-hand side of above tends to zero.
The integrands on the left belong to \(L^1(\R^d)\), so dominated
convergence theorem yields that
\begin{equation}\label{eq:nehari}
K_q+\nu L_q=\gamma P_q.
\end{equation}
For \(r>0\), write
\[
K_q(r):=\int_{B_r}|\nabla q|^2\dd x,\
L_q(r):=\int_{B_r}q^2\dd x,\
P_q(r):=\int_{B_r}q^4\dd x.
\]
Because \(q\) is smooth, we may multiply \eqref{eq:scalareq}
by \(x\cdot\nabla q\) and integrate over \(B_r\).
Integration by parts in the gradient term gives
\[
\begin{aligned}
\int_{B_r}(-\Delta q)(x\cdot\nabla q)\dd x
&=\int_{B_r}\nabla q\cdot\nabla(x\cdot\nabla q)\dd x
  -\int_{\partial B_r}
      \partial_{\mathbf n}q\,(x\cdot\nabla q)\dd\sigma\\
&=\frac{2-d}{2}K_q(r)
  +\frac r2\int_{\partial B_r}|\nabla q|^2\dd\sigma
  -r\int_{\partial B_r}(\partial_{\mathbf n}q)^2\dd\sigma,
\end{aligned}
\]
where \(\mathbf n=x/r\) on \(\partial B_r\). Similarly, we can obtain that
\[
\begin{aligned}
\nu\int_{B_r}q(x\cdot\nabla q)\dd x
&=-\frac{d\nu}{2}L_q(r)
  +\frac{\nu r}{2}\int_{\partial B_r}q^2\dd\sigma,\\
-\gamma\int_{B_r}q^3(x\cdot\nabla q)\dd x
&=\frac{d\gamma}{4}P_q(r)
  -\frac{\gamma r}{4}\int_{\partial B_r}q^4\dd\sigma.
\end{aligned}
\]
Consequently,
\begin{equation}\label{eq:local-pohozaev-scalar}
\frac{2-d}{2}K_q(r)
-\frac{d\nu}{2}L_q(r)
+\frac{d\gamma}{4}P_q(r)
+\mathcal B(r)=0,
\end{equation}
where
\[
\mathcal B(r)
:=r\int_{\partial B_r}
\left[
\frac12|\nabla q|^2-(\partial_{\mathbf n}q)^2
+\frac{\nu}{2}q^2-\frac{\gamma}{4}q^4
\right]\dd\sigma.
\]
Since \(|\partial_{\mathbf n}q|\le|\nabla q|\),
\[
|\mathcal B(r)|
\le C_{\nu,\gamma}\,r
\int_{\partial B_r}
 \bigl(|\nabla q|^2+q^2+q^4\bigr)\dd\sigma.
\]
We obtain that the three functions in this boundary integral belong to \(L^1\).
By the common-boundary-radii conclusion of
Lemma~\ref{lem:reg}, there is one sequence \(r_n\to\infty\)
for which \(\mathcal B(r_n)\to0\).
Passing to the limit in \eqref{eq:local-pohozaev-scalar}
implies that
\begin{equation}\label{eq:poho_scalar}
\frac{d-2}{2}K_q+\frac{d\nu}{2}L_q
=\frac{d\gamma}{4}P_q.
\end{equation}
Substituting \(\gamma P_q=K_q+\nu L_q\) from
\eqref{eq:nehari} into \eqref{eq:poho_scalar}, we obtain
\[
2(d-2)K_q+2d\nu L_q
=dK_q+d\nu L_q,
\]
and hence
\begin{equation}\label{eq:nu}
(4-d)K_q=d\nu L_q.
\end{equation}
Since \(L_q>0\) and  \(K_q>0\), form identity \eqref{eq:nu}, we have
$
\nu=\frac{4-d}{d}\frac{K_q}{L_q}>0.
$
When \(\nu>0\),  we define
$
w(y):=\sqrt{\frac{\gamma}{\nu}}\,
q\left(\frac{y}{\sqrt{\nu}}\right),
$
then
\[
\int_{\R^d}w^2\dd y
=\gamma\nu^{d/2-1}L_q,\
\int_{\R^d}|\nabla w|^2\dd y
=\gamma\nu^{d/2-2}K_q.
\]
Furthermore,
\[
\begin{aligned}
-\Delta_y w+w
&=\sqrt{\frac{\gamma}{\nu}}\,
  \frac1{\nu}
  \left(-\Delta q+\nu q\right)
     \left(\frac{y}{\sqrt{\nu}}\right)=\sqrt{\frac{\gamma}{\nu}}\,
  \frac{\gamma}{\nu}\,
  q\left(\frac{y}{\sqrt{\nu}}\right)^3
=w^3.
\end{aligned}
\]
Thus \(w\) is a positive finite-energy solution of
$
-\Delta w+w=w^3\ \text{in }\R^d.
$
From \cite{GNN,Kwong}, we obtain that
$
w(y)=Q_d(y-y_0).
$
Setting \(a=y_0/\sqrt{\nu}\), then
\[
q(x)=\sqrt{\frac{\nu}{\gamma}}\,
Q_d\bigl(\sqrt{\nu}(x-a)\bigr)
=P^{(\gamma)}_{\nu,a}(x).
\]
 Indeed,
the already established identity \eqref{eq:nu} gives
$
\nu
=\frac{4-d}{d}\,
  \frac{\displaystyle\int_{\R^d}|\nabla q|^2\,\dd x}
       {\displaystyle\int_{\R^d}q^2\,\dd x}.
$
Conversely, the definition of \(P^{(\gamma)}_{\nu,a}\) and
\(-\Delta Q_d+Q_d=Q_d^3\) give that
\[
\nabla_xP^{(\gamma)}_{\nu,a}(x)
=\frac{\nu}{\sqrt\gamma}
 \nabla Q_d\bigl(\sqrt\nu(x-a)\bigr),
\
\Delta_xP^{(\gamma)}_{\nu,a}(x)
=\frac{\nu^{3/2}}{\sqrt\gamma}
 \Delta Q_d\bigl(\sqrt\nu(x-a)\bigr).
\]
Consequently,
\[
-\Delta P^{(\gamma)}_{\nu,a}
+\nu P^{(\gamma)}_{\nu,a}
=\frac{\nu^{3/2}}{\sqrt\gamma}
 \bigl(-\Delta Q_d+Q_d\bigr)
    \bigl(\sqrt\nu(x-a)\bigr)
=\frac{\nu^{3/2}}{\sqrt\gamma}
 Q_d\bigl(\sqrt\nu(x-a)\bigr)^3
=\gamma\bigl(P^{(\gamma)}_{\nu,a}\bigr)^3.
\]
Moreover, with \(y=\sqrt\nu(x-a)\), we have
\[
\int_{\R^d}P^2\,\dd x
=\frac{\nu}{\gamma}\nu^{-d/2}
 \int_{\R^d}Q_d^2\,\dd y,\
\int_{\R^d}|\nabla P|^2\,\dd x
=\frac{\nu^2}{\gamma}\nu^{-d/2}
 \int_{\R^d}|\nabla Q_d|^2\,\dd y.
\]
Both quantities are finite, so this is indeed a positive
finite-energy solution.
\end{proof}
Let $S_d=\int_{\R^d}Q_d^2$. It is easy to see that $Q_d$ satisfies that
\begin{equation*}
\int_{\R^d}|\nabla Q_d|^2=\frac{d}{4-d}S_d,
\
\int_{\R^d}Q_d^4=\frac{4}{4-d}S_d.
\end{equation*}
Consequently, $y=\sqrt{\nu}(x-a)$ yields that
\begin{equation*}
\begin{aligned}
\int_{\R^d}\big(P^{(\gamma)}_{\nu,a}\big)^2=\frac{S_d}{\gamma}\nu^{1-d/2},\
\int_{\R^d}|\nabla P^{(\gamma)}_{\nu,a}|^2=\frac{dS_d}{(4-d)\gamma}\nu^{2-d/2},\
\int_{\R^d}\big(P^{(\gamma)}_{\nu,a}\big)^4
=\frac{4S_d}{(4-d)\gamma^2}\nu^{2-d/2}.
\end{aligned}
\end{equation*}

\section{Proof of Theorem~\ref{The1}}
\label{S2}\label{sec:rigid}
Write $a=u_1$, $m=u_0/\sqrt2$, $z=u_{-1}$. Then
\[
U=\begin{pmatrix}a&m\\ m&z\end{pmatrix},\
U^2=\begin{pmatrix}a^2+m^2&m(a+z)\\ m(a+z)&z^2+m^2\end{pmatrix},\
\tr(U^2)=a^2+z^2+2m^2.
\]
Multiplying $U^2$ by $U$ entry by entry, we have
\begin{align*}
(U^3)_{11}&=(a^2+m^2)a+m(a+z)m=a^3+am^2+am^2+m^2z=a^3+2am^2+zm^2,\\
(U^3)_{12}&=(a^2+m^2)m+m(a+z)z=m(a^2+m^2+az+z^2)=m(a^2+az+z^2+m^2),\\
(U^3)_{21}&=m(a+z)a+(z^2+m^2)m=m(a^2+az+z^2+m^2),\\
(U^3)_{22}&=m(a+z)m+(z^2+m^2)z=am^2+m^2z+z^3+m^2z=z^3+2zm^2+am^2,
\end{align*}
so that
\begin{equation}\label{eq:U3}
U^3=\begin{pmatrix}
a^3+2am^2+zm^2 & m(a^2+az+z^2+m^2)\\
m(a^2+az+z^2+m^2) & z^3+2zm^2+am^2
\end{pmatrix}.
\end{equation}
On the other hand
\[
\sigma_3U=\begin{pmatrix}a&m\\-m&-z\end{pmatrix},\
U\sigma_3=\begin{pmatrix}a&-m\\ m&-z\end{pmatrix},\
\tfrac12(\sigma_3U+U\sigma_3)=\begin{pmatrix}a&0\\0&-z\end{pmatrix}.
\]
Substituting \eqref{eq:U3} into the upper-left entry of \eqref{eq:matrixeq}, we have
\begin{align*}
-\Delta a+(\omega-\lambda)a
&=2c_1(a^3+2am^2+zm^2)+(c_0-c_1)(a^2+z^2+2m^2)a\\
&=2c_1a^3+4c_1am^2+2c_1zm^2+(c_0-c_1)a^3+(c_0-c_1)az^2+2(c_0-c_1)am^2\\
&=(c_0+c_1)a^3+(c_0-c_1)az^2+(2c_0+2c_1)am^2+2c_1zm^2\\
&=(c_0+c_1)a^3+(c_0-c_1)az^2+(c_0+c_1)au_0^2+c_1zu_0^2,
\end{align*}
where we using $2m^2=u_0^2$ in the last step. This is the first line of \eqref{eq9.4}; the lower-right entry gives the third
line by $a\leftrightarrow z$ and $\lambda\mapsto-\lambda$.

For the off-diagonal entry we multiply \eqref{eq:matrixeq} by $\sqrt2$ and use $m=u_0/\sqrt2$, we have
\begin{align*}
&\sqrt2\,m\Big[2c_1(a^2+az+z^2+m^2)+(c_0-c_1)(a^2+z^2+2m^2)\Big]\\
&=u_0\Big[2c_1(a^2+az+z^2+m^2)+(c_0-c_1)(a^2+z^2+2m^2)\Big]\\
&=u_0\Big[\big(2c_1+c_0-c_1\big)(a^2+z^2)+2c_1az+\big(2c_1+2c_0-2c_1\big)m^2\Big]\\
&=u_0\big[(c_0+c_1)(a^2+z^2)+2c_1az+2c_0m^2\big]\\
&=c_0u_0^3+(c_0+c_1)(a^2+z^2)u_0+2c_1azu_0,
\end{align*}
which is the second line of \eqref{eq9.4}. Hence \eqref{eq9.4} and \eqref{eq:matrixeq} are exactly equivalent.

Return to the variables
\begin{equation}\label{eq:tpb}
t=\frac{u_1+u_{-1}}{2},\
p=\frac{u_1-u_{-1}}{2},\
b=\frac{u_0}{\sqrt2},\
H=\begin{pmatrix}p&b\\ b&-p\end{pmatrix},\
h^2=p^2+b^2.
\end{equation}
Let
\[
\sigma_1=\begin{pmatrix}0&1\\1&0\end{pmatrix},
\
\sigma_3=\begin{pmatrix}1&0\\0&-1\end{pmatrix}.
\]
Then \(U=tI+H\) and \(H=p\sigma_3+b\sigma_1\). Since
\(\sigma_1^2=\sigma_3^2=I\) and
\(\sigma_1\sigma_3+\sigma_3\sigma_1=0\), we have \(H^2=h^2I\).
Consequently,
\begin{equation}\label{eq:powers}
\begin{aligned}
&U^2=(t^2+h^2)I+2tH,\ U^3=(t^3+3th^2)I+(3t^2+h^2)H,\\
&\tr(U^2)=2(t^2+h^2),\ \frac12(\sigma_3U+U\sigma_3)=pI+t\sigma_3.
\end{aligned}
\end{equation}
The last identity shows that the \(\lambda\)-dependent term couples
the trace variable \(t\) to the diagonal traceless variable \(p\),
but has no \(\sigma_1\)-component. For the
nonlinear term, \eqref{eq:powers} gives
\begin{align*}
2c_1U^3+(c_0-c_1)\tr(U^2)U
=2\bigl[(c_0+2c_1)t^2+c_0h^2\bigr]H+{}\bigl[2c_0t^3+2(c_0+2c_1)th^2\bigr]I,
\end{align*}
and
\begin{equation}\label{eq:H}
2c_1(3t^2+h^2)H
+2(c_0-c_1)(t^2+h^2)H
=
2\bigl[(c_0+2c_1)t^2+c_0h^2\bigr]H.
\end{equation}
On the other hand, the linear part of \eqref{eq:matrixeq} is
\begin{align*}
(-\Delta+\omega)U
-\frac{\lambda}{2}(\sigma_3U+U\sigma_3)
={}&(-\Delta t+\omega t-\lambda p)I+(-\Delta p+\omega p-\lambda t)\sigma_3+(-\Delta b+\omega b)\sigma_1.
\end{align*}
Equating the coefficients of \(I\) yields
\begin{equation}\label{eq:t}
-\Delta t+\omega t-\lambda p
=2c_0t^3+2(c_0+2c_1)t(p^2+b^2).
\end{equation}
The coefficients of \(\sigma_3\) and \(\sigma_1\), respectively,
give
\begin{align*}
-\Delta p+\omega p-\lambda t
&=2\bigl[(c_0+2c_1)t^2+c_0(p^2+b^2)\bigr]p,\\
-\Delta b+\omega b
&=2\bigl[(c_0+2c_1)t^2+c_0(p^2+b^2)\bigr]b.
\end{align*}
Define the common potential
\begin{equation}\label{eq:V}
V=\omega-2(c_0+2c_1)t^2-2c_0(p^2+b^2).
\end{equation}
The last two equations can then be written as
\begin{equation}\label{eq:pb}
(-\Delta+V)p=\lambda t,
\
(-\Delta+V)b=0.
\end{equation}
Thus \eqref{eq:t} and \eqref{eq:pb} can be obtained from  \eqref{eq:matrixeq}. When \(c_0=c_1=c\), then
\begin{equation}\label{eq:Vc}
V=\omega-2c(3t^2+p^2+b^2),
\end{equation}
and
\[
-\Delta t+\omega t-\lambda p
=2c\bigl(t^3+3t(p^2+b^2)\bigr).
\]
A key observation in the proof of Theorem~\ref{The1}
is that $p$ and $b$ satisfy two equations involving
the same Schr\"odinger operator $-\Delta+V$, namely,
\[
(-\Delta+V)p=\lambda t,\
(-\Delta+V)b=0.
\]
This structure holds independently of the assumption
$c_0=c_1$, which merely reduces \eqref{eq:V}
to \eqref{eq:Vc}.
In particular, by the self-adjointness of $-\Delta+V$,
we formally obtain
\[
\lambda\int_{\mathbb R^d}tb\,dx
=\int_{\mathbb R^d}b(-\Delta+V)p\,dx
=\int_{\mathbb R^d}p(-\Delta+V)b\,dx=0.
\]
The following proposition establishes this
orthogonality identity for arbitrary real-valued
$H^1$ solutions of \eqref{eq9.4}, without any
symmetry or sign assumptions on the components.

\begin{proposition}\label{prop:orth}
Every real $H^1$ solution of \eqref{eq9.4} satisfies
\begin{equation}\label{eq:orth}
\lambda\int_{\R^d}t(x)b(x)\dd x=0.
\end{equation}
Consequently, if $tb$ is nonnegative and not identically zero, then $\lambda=0$.
\end{proposition}

\begin{proof}
By Lemma~\ref{lem:reg}, the functions $t,p,b$ are sufficiently
regular for the following product identities.  Multiplying the first equation in
\eqref{eq:pb} by $b$, the second by $p$, and subtracting, we obtain
\[
b(-\Delta p+Vp)-p(-\Delta b+Vb)=\lambda tb.
\]
Since
\[
\nabla\cdot(b\nabla p-p\nabla b)
=b\Delta p-p\Delta b,
\]
it follows that
\begin{equation}\label{eq:orth-divergence}
-\nabla\cdot(b\nabla p-p\nabla b)=\lambda tb
\ \text{in }\R^d.
\end{equation}

Let $\chi_R\in C_c^\infty(\R^d)$ satisfy
$0\le\chi_R\le1$, $\chi_R=1$ on $B_R$,
$\operatorname{supp}\chi_R\subset B_{2R}$, and
$|\nabla\chi_R|\le C/R$. Set $A_R=B_{2R}\setminus B_R$.
Testing \eqref{eq:orth-divergence} against $\chi_R^2$ and
integrating by parts gives
\[
\lambda\int_{\R^d}\chi_R^2tb\,\dd x
=
2\int_{A_R}\chi_R\nabla\chi_R\cdot
       (b\nabla p-p\nabla b)\,\dd x.
\]
Hence, by Cauchy--Schwarz inequality, we have
\begin{align*}
\left|\lambda\int_{\R^d}\chi_R^2tb\,\dd x\right|
&\le \frac{2C}{R}
 \left(
 \|b\|_{L^2(A_R)}\|\nabla p\|_{L^2(A_R)}
 +\|p\|_{L^2(A_R)}\|\nabla b\|_{L^2(A_R)}
 \right)\\
&\le \frac{2C}{R}
 \left(
 \|b\|_{L^2(\R^d)}\|\nabla p\|_{L^2(\R^d)}
 +\|p\|_{L^2(\R^d)}\|\nabla b\|_{L^2(\R^d)}
 \right)
 \longrightarrow0.
\end{align*}
Moreover, $t,b\in L^2(\R^d)$ imply $tb\in L^1(\R^d)$.
Since $\chi_R^2\to1$ pointwise and $0\le\chi_R^2\le1$,
dominated convergence theorem yields
\[
\lambda\int_{\R^d}tb\,\dd x=0,
\]
which is \eqref{eq:orth}. If $tb\ge0$ and $tb\not\equiv0$,
the regularity of $t$ and $b$ implies
$\int_{\R^d}tb\,\dd x>0$. Consequently, $\lambda=0$.
\end{proof}
The divergence identity used in Proposition~\ref{prop:orth} also has
a useful quotient form. If $b>0$, then
\begin{equation*}
\nabla\cdot(b\nabla p-p\nabla b)=-\lambda tb,
\end{equation*}
and the identity
$b\nabla p-p\nabla b=b^2\nabla(p/b)$ gives that
\begin{equation}\label{eq:quot1}
\nabla\cdot\left(b^2\nabla\frac{p}{b}\right)
=-\lambda tb.
\end{equation}
The following lemma establishes
this proportionality without requiring $p$ to have a fixed sign.

\begin{lemma}\label{lem:prop}
Let $V\in L^\infty(\R^d)$ be real, and let $f,g\in H^1(\R^d)\cap C^2(\R^d)$ solve
\begin{equation}\label{eq:common}
(-\Delta+V)f=0,\ (-\Delta+V)g=0.
\end{equation}
If $g>0$ on $\R^d$, then $f=\kappa g$ for some constant $\kappa\in\R$.
\end{lemma}

\begin{proof}
Let $w=f/g$. Since $g\in C^2(\R^d)$ and $g>0$ everywhere,
$w\in C^2_{\mathrm{loc}}(\R^d)$.
Since
\[
g^2\nabla w=g\nabla f-f\nabla g,
\
\nabla\cdot(g^2\nabla w)=g\Delta f-f\Delta g.
\]
From equations \eqref{eq:common}, we have   $\Delta f=Vf$ and
$\Delta g=Vg$. Thus
\begin{equation}\label{eq:w}
\nabla\cdot(g^2\nabla w)=0
\ \text{in }\R^d.
\end{equation}

Choose $\chi_R\in C_c^\infty(\R^d)$ such that
$0\le\chi_R\le1$, $\chi_R=1$ on $B_R$,
$\operatorname{supp}\chi_R\subset B_{2R}$, and
$|\nabla\chi_R|\le C/R$. Because $g$ is bounded away from zero
on $\operatorname{supp}\chi_R$, the function $\chi_R^2w$ is an
admissible compactly supported test function for \eqref{eq:w}.
Integration by parts gives
\[
I_R
:=\int_{\R^d}\chi_R^2g^2|\nabla w|^2\,\dd x
=-2\int_{\R^d}\chi_R g^2w\,
             \nabla w\cdot\nabla\chi_R\,\dd x.
\]
By Cauchy--Schwarz and Young's inequality, we have
\begin{align*}
I_R
\le 2I_R^{1/2}
 \left(\int_{\R^d}g^2w^2|\nabla\chi_R|^2\,\dd x\right)^{1/2}\le \frac12 I_R
 +2\int_{\R^d}g^2w^2|\nabla\chi_R|^2\,\dd x.
\end{align*}
Since $gw=f$ and $\nabla\chi_R$ is supported in
$A_R=B_{2R}\setminus B_R$, we have that
\begin{equation}\label{eq:west}
I_R
\le 4\int_{\R^d}f^2|\nabla\chi_R|^2\,\dd x
\le \frac{4C^2}{R^2}\int_{A_R}f^2\,\dd x
\longrightarrow0.
\end{equation}
Now fix $A>0$. For every $R>A$, we have $\chi_R=1$ on $B_A$,
and hence
\[
0\le\int_{B_A}g^2|\nabla w|^2\,\dd x\le I_R.
\]
Letting $R\to\infty$ and using \eqref{eq:west} shows that this
integral is zero. As $g>0$ and $\nabla w$ is continuous,
$\nabla w=0$ throughout $B_A$. Since $A$ is arbitrary and
$\R^d$ is connected, $w$ is constant on $\R^d$. Thus
$f=\kappa g$ for some $\kappa\in\R$.
\end{proof}

The following
ordered quotient lemma uses these two facts to eliminate the
subordinate eigenvalue, without imposing a sign condition on it.

\begin{lemma}\label{lem:quot}
When $d\in\{2,3\}$, $\alpha>\beta$ and $\omega>0$.  Suppose $g,f\in H^1(\R^d)\cap C^2(\R^d)$ satisfies
\begin{equation}\label{eq:pair}
-\Delta g+\omega g=\alpha g^3+\beta gf^2,\ -\Delta f+\omega f=\alpha f^3+\beta fg^2,
\end{equation}
and $g>0$, $|f|<g$ everywhere. Then $f\equiv0$.
\end{lemma}

\begin{proof}
Let $z=f/g$. Since $g>0$ and $f,g\in C^2(\R^d)$, then
$z\in C^2_{\mathrm{loc}}(\R^d)$. Moreover, form the the
assumption $|f|<g$, we have
\[
|z(x)|<1\ \text{for every }x\in\R^d.
\]
Since
\[
g^2\nabla z=g\nabla f-f\nabla g,
\]
which implies that
\[
\nabla\cdot(g^2\nabla z)=g\Delta f-f\Delta g.
\]
Using equation \eqref{eq:pair}, we have
\[
\Delta g=\omega g-\alpha g^3-\beta gf^2,
\
\Delta f=\omega f-\alpha f^3-\beta fg^2.
\]
So
\begin{align*}
g\Delta f-f\Delta g=g(\omega f-\alpha f^3-\beta fg^2)
  -f(\omega g-\alpha g^3-\beta gf^2)=(\alpha-\beta)fg(g^2-f^2).
\end{align*}
Since $f=zg$, we obtain
\begin{equation}\label{eq:z}
\nabla\cdot(g^2\nabla z)
=(\alpha-\beta)g^4z(1-z^2)
\ \text{in }\R^d.
\end{equation}

Let $\chi_R$ be the cutoff function in Lemma~\ref{lem:cutoff}, and let
$A_R=B_{2R}\setminus B_R$. The function $\chi_R^2z$ is an
admissible test function: its support is compact, and $g$ has
a positive lower bound on that support. Testing \eqref{eq:z}
with $\chi_R^2z$ and integrating by parts gives
\begin{align*}
&I_R+(\alpha-\beta)J_R
=-2\int_{\R^d}\chi_R g^2z\,
                 \nabla z\cdot\nabla\chi_R\,\dd x,\\
I_R&:=\int_{\R^d}\chi_R^2g^2|\nabla z|^2\,\dd x,\ J_R:=\int_{\R^d}\chi_R^2g^4z^2(1-z^2)\,\dd x.
\end{align*}
Both $I_R$ and $J_R$ are nonnegative. By Cauchy--Schwarz
and Young's inequality, we have
\begin{align*}
I_R+(\alpha-\beta)J_R
&\le
2I_R^{1/2}
\left(\int_{\R^d}g^2z^2|\nabla\chi_R|^2\,\dd x\right)^{1/2}\le \frac12 I_R
   +2\int_{\R^d}g^2z^2|\nabla\chi_R|^2\,\dd x.
\end{align*}
Because $gz=f$ and $|\nabla\chi_R|\le C/R$ on $A_R$, it follows that
\begin{equation}\label{eq:zest}
\frac12 I_R+(\alpha-\beta)J_R
\le 2\int_{\R^d}f^2|\nabla\chi_R|^2\,\dd x
\le \frac{2C^2}{R^2}\int_{A_R}f^2\,\dd x
\longrightarrow0.
\end{equation}
To pass to the limit in $J_R$, observe that
\[
0\le g^4z^2(1-z^2)
=f^2(g^2-f^2)\le f^2g^2.
\]
The embedding $H^1(\R^d)\hookrightarrow
L^4(\R^d)$ gives that $f^2g^2\in L^1(\R^d)$. Dominated
convergence theorem and \eqref{eq:zest} imply that
\[
(\alpha-\beta)
\int_{\R^d}g^4z^2(1-z^2)\,\dd x=0.
\]
Since $g>0$, $\alpha-\beta>0$ and $1-z^2>0$,
we conclude that $z=0$ almost everywhere. It follows from the continuity of  $z$, we have
$z\equiv0$, and hence $f\equiv0$.
\end{proof}

By \eqref{eq:pb},
$p$ and $b$ solve the same  equation with potential $V$. From Lemma~\ref{lem:prop}, we know that there exists   a constant $\kappa\in\R$
such that
\begin{equation}\label{eq:kappa}
p=\kappa b\ \text{on }\R^d.
\end{equation}
Consequently,
\[
H(x)=b(x)K_\kappa,\
K_\kappa=
\begin{pmatrix}
\kappa&1\\
1&-\kappa
\end{pmatrix},
\
K_\kappa^2=(1+\kappa^2)I.
\]
Writing $s_\kappa=\sqrt{1+\kappa^2}$, then the eigenvalues of
$K_\kappa$ are $s_\kappa$ and $-s_\kappa$. Since $K_\kappa$
is real symmetric, there exists a
orthogonal matrix $O$ such that
$O^TK_\kappa O=\diag(s_\kappa,-s_\kappa)$. Hence
\begin{equation}\label{eq:eigen}
O^TU(x)O=\diag(q_+(x),q_-(x)),
\
q_\pm(x)=t(x)\pm s_\kappa b(x).
\end{equation}

\begin{proposition}\label{prop:eigen}
Assume $\lambda=0$, $b>0$, and \eqref{eq:kappa} holds. The two eigenvalues in \eqref{eq:eigen} belong to $H^1(\R^d)$ and satisfies the following systems
\begin{equation}\label{eq:eigensys}
-\Delta q_++\omega q_+=(c_0+c_1)q_+^3+(c_0-c_1)q_+q_-^2,\
-\Delta q_-+\omega q_-=(c_0+c_1)q_-^3+(c_0-c_1)q_-q_+^2.
\end{equation}
\end{proposition}

\begin{proof}
Let $s_\kappa=\sqrt{1+\kappa^2}$. From  \eqref{eq:eigen}, we have
$q_\pm=t\pm s_\kappa b$. Since $t,b\in H^1(\R^d)$ and
$s_\kappa$ is constant, we have $q_\pm\in H^1(\R^d)$.
Moreover, the orthogonal matrix $O$ is independent of $x$.
Thus,
$
Q:=O^TUO=\diag(q_+,q_-),
$
and
$
O^T(\Delta U)O=\Delta Q.
$
 In
particular,
\[
O^TU^3O=(O^TUO)^3=Q^3,
\
\tr(U^2)=\tr(O^TU^2O)=\tr(Q^2)=q_+^2+q_-^2.
\]
Setting $\lambda=0$ in \eqref{eq:matrixeq} and conjugating
the resulting equation by $O$, we have
\[
-\Delta Q+\omega Q
=2c_1Q^3+(c_0-c_1)(q_+^2+q_-^2)Q.
\] Equating the
$(1,1)$-entries, we obtain
\begin{align*}
-\Delta q_++\omega q_+
=2c_1q_+^3
 +(c_0-c_1)(q_+^2+q_-^2)q_+=(c_0+c_1)q_+^3
 +(c_0-c_1)q_+q_-^2.
\end{align*}
Similarly, the $(2,2)$-entries give
\begin{align*}
-\Delta q_-+\omega q_-
=2c_1q_-^3
 +(c_0-c_1)(q_+^2+q_-^2)q_-=(c_0+c_1)q_-^3
 +(c_0-c_1)q_-q_+^2.
\end{align*}
\end{proof}
Assume $u_1,u_0,u_{-1}>0$ in $\R^d$. By \eqref{eq:tpb}, we have
\[
t=\frac{u_1+u_{-1}}{2}>0,\
b=\frac{u_0}{\sqrt2}>0,\
t^2-p^2=u_1u_{-1}>0.
\]
By Cauchy--Schwarz inequality and Proposition~\ref{prop:orth}, we have
\[
0<\int_{\R^d}tb\,\dd x
\leq \|t\|_{L^2}\|b\|_{L^2}<\infty,
\]
and $\lambda\int_{\R^d}tb\,\dd x=0$, which implies that $\lambda=0.$
 By \eqref{eq:eigen}, there is a fixed
orthogonal matrix $O$ such that
\[
O^TUO=\operatorname{diag}(q_+,q_-),\
q_\pm=t\pm s_\kappa b,\ s_\kappa=\sqrt{1+\kappa^2}.
\]
Hence
\begin{equation}\label{eq:dom}
q_+-|q_-|
=\min\{q_+-q_-,q_++q_-\}
=2\min\{s_\kappa b,t\}>0
\ \text{in }\R^d.
\end{equation}
The coefficients in Proposition~\ref{prop:eigen} satisfy
\[
\alpha=c_0+c_1,\
\beta=c_0-c_1,\
\alpha-\beta=2c_1>0.
\]
Together with \eqref{eq:dom} and  Lemma~\ref{lem:quot}, we have
\[
q_-\equiv0,\
U=q_+vv^T,\ v=O(1,0)^T.
\]

\begin{lemma}\label{lem:elim}
Under the hypotheses of Theorem~\ref{The1}, the eigenvalue $q_-$ in \eqref{eq:eigen} vanishes identically.
\end{lemma}

\begin{proof}
Set $\alpha=c_0+c_1$ and $\beta=c_0-c_1$. By
Proposition~\ref{prop:eigen}, Lemma~\ref{lem:reg}, and
\eqref{eq:eigen}, the pair $(q_+,q_-)$ solves \eqref{eq:eigensys}
and satisfies
\[
q_\pm\in H^1(\R^d)\cap C^2(\R^d),\
\omega>0,\ \alpha-\beta=2c_1>0,\ q_+>|q_-|.
\]
Set $z=q_-/q_+$, so that $|z|<1$. By \eqref{eq:eigensys}, we have
\begin{align*}
q_+^2\nabla z
  &=q_+\nabla q_--q_-\nabla q_+,\\
\nabla\cdot(q_+^2\nabla z)
  &=q_+\Delta q_--q_-\Delta q_+=(\alpha-\beta)q_+q_-(q_+^2-q_-^2)=2c_1q_+^4z(1-z^2).
\end{align*}
For $0<r<R$, the cutoff estimate \eqref{eq:zest} in
Lemma~\ref{lem:quot} gives
\begin{align*}
0
\le 2c_1\int_{B_r}q_+^4z^2(1-z^2)\,\dd x
&\le \frac12\int_{\R^d}\chi_R^2q_+^2|\nabla z|^2\,\dd x
   +2c_1\int_{\R^d}\chi_R^2q_+^4z^2(1-z^2)\,\dd x\\
   &\le \frac{C}{R^2}\int_{B_{2R}\setminus B_R}q_-^2\,\dd x
\longrightarrow 0
\ (R\to\infty).
\end{align*}
Since $r>0$ is arbitrary and $2c_1q_+^4(1-z^2)>0$, we obtain
\[
z\equiv0,\ q_-=q_+z\equiv0\ \text{in }\R^d.
\]
\end{proof}

\begin{proof}[Proof of Theorem~\ref{The1}]
\emph{Step 1.}
By \eqref{eq:tpb}, we have
\[
t=\frac{u_1+u_{-1}}2>0,\ b=\frac{u_0}{\sqrt2}>0,\
0<\int_{\R^d}tb\,\dd x\le \|t\|_2\|b\|_2<\infty.
\]
By Proposition~\ref{prop:orth} and Lemma~\ref{lem:prop}, we get
$
\lambda\int_{\R^d}tb\,\dd x=0,
$
$\lambda=0$ and $p=\kappa b,\ \kappa\in\R.$
Since $s_\kappa=\sqrt{1+\kappa^2}$, \eqref{eq:eigen} implies that there exists a fixed
orthogonal eigenbasis and $q_\pm=t\pm s_\kappa b$. In particular,
\begin{equation}\label{eq:theorem-order}
q_+-|q_-|
=\min\{q_+-q_-,q_++q_-\}
=2\min\{s_\kappa b,t\}>0
\ \text{in }\R^d.
\end{equation}

\medskip
\noindent\emph{Step 2.}
By Proposition~\ref{prop:eigen}, we know that  $(q_+,q_-)$ solves
\eqref{eq:eigensys} with
\[
\alpha=c_0+c_1,\ \beta=c_0-c_1,\
\alpha-\beta=2c_1>0.
\]
Since $\omega>0$ and \eqref{eq:theorem-order} holds,
Lemma~\ref{lem:elim} implies  $q_-\equiv0$. Set
\[
v=\frac1{\sqrt{2s_\kappa}}
\begin{pmatrix}\sqrt{s_\kappa+\kappa}\\[1mm]\sqrt{s_\kappa-\kappa}
\end{pmatrix},
\
v^Tv=1,\
s_\kappa(2vv^T-I)=
\begin{pmatrix}\kappa&1\\1&-\kappa\end{pmatrix}.
\]
The spectral decomposition becomes
\begin{equation}\label{eq:resolution}
U=q_+vv^T+q_-(I-vv^T)=q_+vv^T.
\end{equation}
Both entries of $v$ are positive, so $v=(\cos\theta,\sin\theta)^T$
for a unique $\theta\in(0,\pi/2)$. Thus
\[
\begin{pmatrix}u_1\\u_0\\u_{-1}\end{pmatrix}
=q_+
\begin{pmatrix}
\cos^2\theta\\
\sqrt2\sin\theta\cos\theta\\
\sin^2\theta
\end{pmatrix},
\
u_1u_{-1}=\frac{u_0^2}{2},
\
\kappa=\frac{u_1-u_{-1}}{\sqrt2\,u_0}.
\]

\medskip
\noindent\emph{Step 3.}
With $q_-=0$, the equation \eqref{eq:eigensys} reduces to
\begin{equation}\label{eq:scalarq}
-\Delta q_++\omega q_+=(c_0+c_1)q_+^3.
\end{equation}
Since $q_+\in H^1(\R^d)$, $q_+>0$, and $c_0+c_1>0$, by
Proposition~\ref{prop:scalar}, we have
\[
q_+=P_{\omega,a}^{(c_0+c_1)},\
\{a\}=\operatorname*{arg\,max}_{x\in\R^d}q_+(x).
\]
This proves \eqref{eq:rankone}. The parameters are determined by
\[
q_+=\tr U=u_1+u_{-1},\
\theta=\arctan\sqrt{\frac{u_{-1}(x)}{u_1(x)}}
\ (x\in\R^d).
\]

\medskip
\noindent\emph{Step 4.}
For $a\in\R^d$ and $\theta\in(0,\pi/2)$, take
\[
\lambda=0,\ q=P_{\omega,a}^{(c_0+c_1)},\
v=(\cos\theta,\sin\theta)^T,\ P=vv^T,\ U=qP.
\]
Since $P^2=P$ and $\tr P=1$,
\begin{align*}
-\Delta U+\omega U=(-\Delta q+\omega q)P=(c_0+c_1)q^3P=2c_1U^3+(c_0-c_1)\tr(U^2)U.
\end{align*}
Thus $U$ satisfies \eqref{eq:matrixeq}. Its entries give a strictly
positive spinor solving \eqref{eq9.4}.
\end{proof}

\section{Proof of Theorem~\ref{The2}}
\label{S3}\label{sec:exhaust}


Assume $c_0=c_1=c>0$ and $u_j\geq0$ for $j=1,0,-1$.
By Lemma~\ref{lem:reg}, we have  $u_j\in C^2(\R^d)\cap L^\infty(\R^d)$.
The middle equation is
\begin{equation}\label{eq:mid}
-\Delta u_0+a_0u_0=0,\
a_0=\omega-cu_0^2-2c(u_1^2+u_{-1}^2+u_1u_{-1})
\in L^\infty(\R^d).
\end{equation}
The strong maximum principle implies that
\begin{equation}\label{eq:zeropos}
u_0\equiv0\ \text{or}\ u_0>0\ \text{in }\R^d.
\end{equation}
Set $\nu_\pm=\omega\mp\lambda$. Then
\begin{equation}\label{eq:outer}
-\Delta u_{\pm1}+a_\pm u_{\pm1}=c\,u_{\mp1}u_0^2,\
a_\pm=\nu_\pm-2c(u_{\pm1}^2+u_0^2).
\end{equation}
Since
\[
-\Delta u_{\pm1}+a_\pm^+u_{\pm1}
=c\,u_{\mp1}u_0^2+a_\pm^-u_{\pm1}\ge0,
\]
if $u_0>0$, then \eqref{eq:outer} implies that
\[
u_{\pm1}\equiv0.
\]
So $c\,u_0^2u_{\mp1}\equiv0$, which implies that $u_{\mp1}\equiv0.$
Let $\mathcal S(u)=\{j\in\{1,0,-1\}:u_j\not\equiv0\}$.
The possible component supports are therefore
if \(u_0\equiv 0\), then
\[
\mathcal{S}(u)\in
\bigl\{\varnothing,\{1\},\{-1\},\{1,-1\}\bigr\}.
\]
if \(u_0>0\), then
\[
\mathcal{S}(u)\in
\bigl\{\{0\},\{1,0,-1\}\bigr\}.
\]
The first five supports reduce to scalar equations:
If \(u_0\equiv0\), the two outer equations decouple:
\[
-\Delta u_{\pm1}+\nu_\pm u_{\pm1}=2c\,u_{\pm1}^3.
\]
If \(\mathcal S(u)=\{0\}\), the middle component satisfies
\[
-\Delta u_0+\omega u_0=c\,u_0^3.
\]
If $\mathcal S(u)=\{1,0,-1\}$, all three components are strictly
positive and Theorem~\ref{The1} applies.
\begin{lemma}\label{lem:support}
Let $u$ be a componentwise nonnegative solution under the hypotheses of Theorem~\ref{The2}. Its set of nonzero
components is one of
\begin{equation}\label{eq:supports}
\varnothing,\ \{0\},\ \{1\},\ \{-1\},\ \{1,-1\},\ \{1,0,-1\}.
\end{equation}
The supports $\{1,0\}$ and $\{0,-1\}$ cannot occur.
\end{lemma}

\begin{proof}
Set
\[
\mathcal S(u):=\operatorname{supp}_{\mathrm{comp}}u
=\{j\in\{1,0,-1\}:u_j\not\equiv0\},\
\nu_\pm=\omega\mp\lambda.
\]
By \eqref{eq:zeropos}, we have  $u_0\equiv0$ or $u_0>0$ in $\R^d$.

\smallskip
\noindent\emph{If $u_0\equiv0$.}
Since $c_0-c_1=0$, the outer equations reduce to
\[
-\Delta u_{\pm1}+(\nu_\pm-2cu_{\pm1}^2)u_{\pm1}=0,\
\|\nu_\pm-2cu_{\pm1}^2\|_\infty
\le |\nu_\pm|+2c\|u_{\pm1}\|_\infty^2<\infty.
\]
Lemma~\ref{lem:reg} and the positivity alternative give
$
u_{\pm1}\equiv0\ \text{or}\ u_{\pm1}>0,
$
which implies that $\mathcal S(u)\in\{\varnothing,\{1\},\{-1\},\{1,-1\}\}.$
\smallskip
\noindent\emph{If $u_0>0$.}
Set $a_\pm=\nu_\pm-2c(u_{\pm1}^2+u_0^2)$ and write
$a_\pm=a_\pm^+-a_\pm^-$, with $a_\pm^\pm\ge0$.
By \eqref{eq:outer}, we have
\[
-\Delta u_{\pm1}+a_\pm^+u_{\pm1}
=c\,u_{\mp1}u_0^2+a_\pm^-u_{\pm1}\ge0.
\]
The strong maximum principle implies that  $u_{\pm1}\equiv0$ or
$u_{\pm1}>0$. If  $u_{\pm1}\equiv0$, by \eqref{eq:outer}, we have $c\,u_{\mp1}u_0^2\equiv0, $ which implies that $u_{\mp1}\equiv0.$
Thus
\[
(u_1,u_{-1})\equiv(0,0)\ \text{or}\ u_1,u_{-1}>0.
\]
So $\mathcal S(u)\in\{\{0\},\{1,0,-1\}\}.$
These two lists give \eqref{eq:supports}. In particular,
$\mathcal S(u)\notin\{\{1,0\},\{0,-1\}\}$.
\end{proof}

\begin{proof}[Proof of Theorem~\ref{The2}]
By Lemma~\ref{lem:support}, it suffices to consider the support
classes in \eqref{eq:supports}.

\medskip
\noindent\emph{Case 1: $u_0>0$ and $u_1=u_{-1}\equiv0$.}
In \eqref{eq:mid}, $a_0=\omega-cu_0^2$, so
\begin{equation}\label{eq:midonly}
-\Delta u_0+\omega u_0=cu_0^3.
\end{equation}
From Proposition~\ref{prop:scalar}, we have
\[
u=(0,Z_{\omega,a},0),\
Z_{\omega,a}=P^{(c)}_{\omega,a},\
\{a\}=\operatorname*{arg\,max}_{x\in\R^d}u_0(x).
\]
Conversely, substituting this profile into
\eqref{eq:outer} and \eqref{eq:midonly}, we have
\[
\begin{cases}
0=0, & \text{in both outer equations},\\
-\Delta Z_{\omega,a}+\omega Z_{\omega,a}-cZ_{\omega,a}^3=0,
   & \text{in the middle equation}.
\end{cases}
\]
Hence $\lambda\in\R$ is arbitrary in class \textup{(ii)}.

\medskip
\noindent\emph{Case 2: $u_0>0$ and at least one outer component
is nonzero.}
By Lemma~\ref{lem:support}, we have
\[
u_0>0,\ (u_1,u_{-1})\not\equiv(0,0),
\]
which implies that $u_1,u_0,u_{-1}>0.$
Since $c_0+c_1=2c$, Theorem~\ref{The1} gives class \textup{(i)}:
\begin{equation}\label{eq:interior}
\lambda=0,\ U=P^{(2c)}_{\omega,a}vv^T,\
v=(\cos\theta,\sin\theta)^T,\
a\in\R^d,\ 0<\theta<\frac{\pi}{2}.
\end{equation}

\medskip
\noindent\emph{Case 3: $u_0\equiv0$.}
Since $c_0-c_1=0$,
\begin{equation}\label{eq:outerdec}
-\Delta u_{\pm1}+\nu_\pm u_{\pm1}=2cu_{\pm1}^3,
\ \nu_\pm=\omega\mp\lambda.
\end{equation}
For an occupied component $w=u_{\pm1}$, set
\[
(A,B,D)=
\left(\int_{\R^d}|\nabla w|^2\,\dd x,\,
      \int_{\R^d}w^2\,\dd x,\,
      \int_{\R^d}w^4\,\dd x\right).
\]
The energy and Pohozaev identities give
\[
\left\{
\begin{aligned}
A+\nu_\pm B&=2cD,\\
(d-2)A+d\nu_\pm B&=dcD,
\end{aligned}
\right.
\]
which implies that $\nu_\pm=\frac{4-d}{d}\frac{A}{B}>0$. Proposition~\ref{prop:scalar} also
yields
\[
u_{\pm1}=P_\pm:=P^{(2c)}_{\nu_\pm,a_\pm},
\
\{a_\pm\}=\operatorname*{arg\,max}_{x\in\R^d}u_{\pm1}(x).
\]
Since the outer equations in \eqref{eq:outerdec} decouple, each
nonzero component requires a positive frequency, whereas a vanishing
component satisfies its equation for every value of the corresponding
frequency.

If only the \(+1\) component is present, we obtain class~\textup{(iii)},
\[
u=(P_+,0,0),\ \nu_+=\omega-\lambda>0,
\]
which occurs precisely when \(\lambda<\omega\).
Similarly, if only the \(-1\) component is present, we obtain
class~\textup{(iv)},
\[
u=(0,0,P_-),\ \nu_-=\omega+\lambda>0,
\]
which occurs precisely when \(\lambda>-\omega\).

When both outer components are present, the two positivity conditions
must hold simultaneously. Thus class~\textup{(v)} is given by
\[
u=(P_+,0,P_-),\
\min\{\nu_+,\nu_-\}=\omega-|\lambda|>0.
\]
Since each scalar equation is invariant under translation, the centers
\(a_+\) and \(a_-\) may be chosen independently in \(\mathbb R^d\).\\
Finally, if both outer components vanish, then \(u=(0,0,0)\).
This gives class~\textup{(vi)} for every \(\lambda\in\mathbb R\).

At $c_0=c_1=c$, write \eqref{eq:matrixeq} as
\begin{equation}\label{eq:matrixclasses}
\mathcal R_{\omega,\lambda}(U)
:=-\Delta U+\omega U
-\frac{\lambda}{2}(\sigma_3U+U\sigma_3)-2cU^3=0 .
\end{equation}
Set
\[
E_+=\begin{pmatrix}1&0\\0&0\end{pmatrix},\
E_-=\begin{pmatrix}0&0\\0&1\end{pmatrix},\
\sigma_1=\begin{pmatrix}0&1\\1&0\end{pmatrix}.
\]
For class \textup{(ii)}, put $Z=Z_{\omega,a}$ and $U=Z\sigma_1/\sqrt2$.
Then
\[
U^3=\frac{Z^3}{2\sqrt2}\sigma_1,\
\sigma_3U+U\sigma_3=0,\
\mathcal R_{\omega,\lambda}(U)
=\frac{-\Delta Z+\omega Z-cZ^3}{\sqrt2}\,\sigma_1=0 .
\]
For classes \textup{(iii)}--\textup{(vi)}, put
$U=w_+E_++w_-E_-$, with $w_\pm=u_{\pm1}$. Since
\[
E_\pm^2=E_\pm,\ E_+E_-=E_-E_+=0,\
\sigma_3E_\pm+E_\pm\sigma_3=\pm2E_\pm,
\]
we have
\[
\begin{aligned}
U^3=w_+^3E_++w_-^3E_-,\ \mathcal R_{\omega,\lambda}(U)=\sum_{\tau\in\{+,-\}}
  \bigl(-\Delta w_\tau+\nu_\tau w_\tau-2cw_\tau^3\bigr)E_\tau
=0 .
\end{aligned}
\]
The last equality follows from \eqref{eq:outerdec}, including
$w_\tau\equiv0$. For class \textup{(i)}, set
$q=P^{(2c)}_{\omega,a}$ and $P=vv^T$. By $P^2=P$,
\[
\mathcal R_{\omega,0}(qP)
=\bigl(-\Delta q+\omega q-2cq^3\bigr)P=0.
\]
Thus all six classes solve \eqref{eq:matrixeq}, and hence
\eqref{eq9.4}. Lemma~\ref{lem:support} and the scalar classification
exhaust the nonnegative solutions.
\end{proof}

\begin{remark}
Fix \(\omega>0\) and write \(\nu_\pm=\omega\mp\lambda\).
The middle-only support \(\{0\}\) is admissible for every \(\lambda\).
The remaining nonempty supports depend on the signs of \(\nu_\pm\).

If \(\lambda\le -\omega\), then \(\nu_-\le0<\nu_+\), so the only
nonempty supports are
$
\{0\},\ \{1\}.
$
In particular, at \(\lambda=-\omega\) one has \(\nu_-=0\) and
\(u_{-1}\equiv0\).

If \(0<|\lambda|<\omega\), both outer frequencies are positive.
The outer components may therefore occur separately or together,
and the nonempty supports are
$
\{0\},\ \{1\},\ \{-1\},\ \{1,-1\}.
$
At \(\lambda=0\), these four supports remain admissible.
The rank-one family gives the additional support
$
\{1,0,-1\}.
$

Finally, if \(\lambda\ge\omega\), then \(\nu_+\le0<\nu_-\), so the
only nonempty supports are
$
\{0\},\ \{-1\}.
$
In particular, at \(\lambda=\omega\) one has \(\nu_+=0\) and
\(u_1\equiv0\). In every case, the zero solution realizes the empty support.
\end{remark}

\section{Proof of Theorem~\ref{thm:outer}}
\label{S4}\label{sec:outer}

\begin{proof}[Proof of Theorem~\ref{thm:outer}]
Set $(v,w)=(u_1,u_{-1})$. For $u_0\equiv0$,  the outer equations are
\begin{equation}\label{eq:outerpair}
\begin{aligned}
-\Delta v+(\omega-\lambda)v
  &=(c_0+c_1)v^3+(c_0-c_1)vw^2,\\
-\Delta w+(\omega+\lambda)w
  &=(c_0+c_1)w^3+(c_0-c_1)wv^2.
\end{aligned}
\end{equation}
Set
\begin{equation}\label{eq:alphabeta}
\alpha=c_0+c_1,\ \beta=c_0-c_1.
\end{equation}
When
$
c_0>c_1>0,
$
we have  $$0<\beta<\alpha,\
\alpha+\beta=2c_0,\ \alpha-\beta=2c_1.$$
For $\lambda=0$, use the scaling
\begin{equation}\label{eq:scale}
y=\sqrt{\omega}\,x,\
(\widetilde v,\widetilde w)(y)
=\omega^{-1/2}(v,w)\!\left(\frac{y}{\sqrt{\omega}}\right).
\end{equation}
In the first equation, we have
\[
-\Delta_x v+\omega v
=\omega^{3/2}(-\Delta_y\widetilde v+\widetilde v),
\
\alpha v^3+\beta vw^2
=\omega^{3/2}(\alpha\widetilde v^3+\beta\widetilde v\widetilde w^2).
\]
Applying the same scaling to the second equation gives
\begin{equation}\label{eq:CLWY}
\begin{cases}
-\Delta\widetilde v+\widetilde v
 =\alpha\widetilde v^3+\beta\widetilde v\widetilde w^2,\\
-\Delta\widetilde w+\widetilde w
 =\alpha\widetilde w^3+\beta\widetilde w\widetilde v^2.
\end{cases}
\end{equation}
For $f=v,w$, the corresponding rescaled function satisfies $f>0$, which implies that
\[
 \widetilde f>0,\
\|\widetilde f\|_2^2=\omega^{d/2-1}\|f\|_2^2,\
\|\nabla\widetilde f\|_2^2
=\omega^{d/2-2}\|\nabla f\|_2^2.
\]
In particular, $H^1(\R^d)\hookrightarrow L^4(\R^d)$ gives that
$
\int_{\R^d}\widetilde v^2\widetilde w^2\,\dd y
\le \|\widetilde v\|_4^2\|\widetilde w\|_4^2<\infty.
$
Testing \eqref{eq:CLWY} as in Lemma~\ref{lem:cutoff},  we have
\[
\int_{\R^d}(|\nabla f|^2+f^2)\,\dd y
=\alpha\int_{\R^d}f^4\,\dd y+\beta\int_{\R^d}f^2g^2\,\dd y,
\
(f,g)\in\{(\widetilde v,\widetilde w),(\widetilde w,\widetilde v)\}.
\]
For $z=\widetilde v/\widetilde w$, the quotient identity is
\begin{align*}
\nabla\cdot(\widetilde w^2\nabla z)
&=\widetilde w\Delta\widetilde v
  -\widetilde v\Delta\widetilde w=(\alpha-\beta)\widetilde w^4z(1-z^2).
\end{align*}
Here $z>0$ alone gives no sign for $1-z^2$. To obtain
synchronization, we apply \cite{CLWY} with
\[
d\in\{2,3\},\
(\widetilde v,\widetilde w)\in H^1(\R^d)^2,\
\widetilde v,\widetilde w>0,\
\mu_1=\mu_2=\alpha,\ 0<\beta<\alpha.
\]
Set
\begin{equation}\label{eq:Acal}
A=(\alpha+\beta)^{-1/2}=(2c_0)^{-1/2}.
\end{equation}
The pair $(AQ_d,AQ_d)$ solves \eqref{eq:CLWY}, since
\[
(-\Delta+1)(AQ_d)=AQ_d^3
=(\alpha+\beta)A^3Q_d^3.
\]
Uniqueness up to simultaneous translation gives
\[
\widetilde v(y)=\widetilde w(y)=AQ_d(y-y_0),
\ y_0\in\R^d.
\]
With $a=y_0/\sqrt{\omega}$, \eqref{eq:scale} implies that
\[
v(x)=w(x)=
\sqrt{\frac{\omega}{2c_0}}\,
Q_d\bigl(\sqrt{\omega}(x-a)\bigr)
=P^{(2c_0)}_{\omega,a}(x),
\
\{a\}=\operatorname*{arg\,max}_{x\in\R^d}v(x).
\]
Conversely, for $P=P^{(2c_0)}_{\omega,a}$,
\[
u=(P,0,P),\ \lambda=0,\
-\Delta P+\omega P
=2c_0P^3
=(c_0+c_1)P^3+(c_0-c_1)P^3.
\]
Thus both outer equations hold, and the middle equation is $0=0$.
\end{proof}

\section{Proofs of Theorems~\ref{thm:constraints2d}--\ref{thm:outerconstraints}}
\label{sec:mass}

For
\[
P^{(\gamma)}_{\nu,a}(x)
=\sqrt{\frac{\nu}{\gamma}}\,
 Q_d\bigl(\sqrt{\nu}(x-a)\bigr),
\]
the substitution $y=\sqrt{\nu}(x-a)$ gives
\begin{equation}\label{eq:masscale}
\|P^{(\gamma)}_{\nu,a}\|_2^2
=\frac{\nu}{\gamma}\nu^{-d/2}
  \int_{\R^d}Q_d^2\,\dd y
=\frac{S_d}{\gamma}\nu^{1-d/2},
\ S_d=\int_{\R^d}Q_d^2\,\dd y.
\end{equation}
For $c_0=c_1=c>0$, set
\begin{equation}\label{eq:Cd}
C_d=\frac{S_d}{2c},\
m_d(\nu)=C_d\nu^{1-d/2}.
\end{equation}

\begin{proposition}
\label{prop:table}
For classes \textup{(i)}--\textup{(v)} of Theorem~\ref{The2},
\begin{equation}\label{eq:table}
\begin{aligned}
\textup{(i)}\quad&
 (N,M)=\bigl(m_d(\omega),m_d(\omega)\cos(2\theta)\bigr),
\ \lambda=0,\\
\textup{(ii)}\quad&
 (N,M)=\bigl(2m_d(\omega),0\bigr),\\
\textup{(iii)}\quad&
 (N,M)=\bigl(m_d(\nu_+),m_d(\nu_+)\bigr),\\
\textup{(iv)}\quad&
 (N,M)=\bigl(m_d(\nu_-),-m_d(\nu_-)\bigr),\\
\textup{(v)}\quad&
 (N,M)=\bigl(m_d(\nu_+)+m_d(\nu_-),
             m_d(\nu_+)-m_d(\nu_-)\bigr).
\end{aligned}
\end{equation}
\end{proposition}

\begin{proof}
For $j\in\{1,0,-1\}$, set
\[
N_j=\|u_j\|_{L^2(\R^d)}^2,\
N(u)=N_1+N_0+N_{-1},\ M(u)=N_1-N_{-1}.
\]
By \eqref{eq:masscale} and \eqref{eq:Cd}, for $\nu>0$ and
$a\in\R^d$, we have
\begin{align*}
\bigl\|P^{(2c)}_{\nu,a}\bigr\|_2^2
  &=\frac{S_d}{2c}\nu^{1-d/2}=m_d(\nu),\\
\bigl\|P^{(c)}_{\nu,a}\bigr\|_2^2
  &=\frac{S_d}{c}\nu^{1-d/2}=2m_d(\nu).
\end{align*}

\medskip
\noindent\emph{Class \textup{(i)}}
By Theorem~\ref{The1}, we obtain that
\[
\lambda=0,\ q=P^{(2c)}_{\omega,a},\
(u_1,u_0,u_{-1})
=q\bigl(\cos^2\theta,\sqrt{2}\sin\theta\cos\theta,\sin^2\theta\bigr),
\ 0<\theta<\frac{\pi}{2}.
\]
Since $\|q\|_2^2=m_d(\omega)$, the three component masses are
\begin{align*}
N_1
 &=\int_{\R^d}q^2\cos^4\theta\,\dd x
   =m_d(\omega)\cos^4\theta,\\
N_0
 &=\int_{\R^d}2q^2\sin^2\theta\cos^2\theta\,\dd x
   =2m_d(\omega)\sin^2\theta\cos^2\theta,\\
N_{-1}
 &=\int_{\R^d}q^2\sin^4\theta\,\dd x
   =m_d(\omega)\sin^4\theta.
\end{align*}
Therefore,
\begin{align*}
N(u)
 &=m_d(\omega)
   \bigl(\cos^4\theta+2\sin^2\theta\cos^2\theta+\sin^4\theta\bigr)=m_d(\omega)(\cos^2\theta+\sin^2\theta)^2
  =m_d(\omega).
\end{align*}
and
\begin{align*}
M(u)
 &=m_d(\omega)(\cos^4\theta-\sin^4\theta)=m_d(\omega)(\cos^2\theta-\sin^2\theta)
                (\cos^2\theta+\sin^2\theta)\\
 &=m_d(\omega)\cos(2\theta)
  =N(u)\cos(2\theta).
\end{align*}

\medskip
\noindent\emph{Class \textup{(ii)}:}
Since
\[
u=(0,P^{(c)}_{\omega,a},0),\
N_1=N_{-1}=0,\
N_0=\bigl\|P^{(c)}_{\omega,a}\bigr\|_2^2.
\]
Consequently,
\[
N(u)=N_0
=\frac{S_d}{c}\omega^{1-d/2}=2m_d(\omega),
\
M(u)=0-0=0.
\]

\medskip
\noindent\emph{Class \textup{(iii)}:}
For $\nu_+=\omega-\lambda>0$, then
\[
u=(P^{(2c)}_{\nu_+,a},0,0),\
N_1=\frac{S_d}{2c}\nu_+^{1-d/2}=m_d(\nu_+),\
N_0=N_{-1}=0.
\]
It follows that
\[
N(u)=N_1=m_d(\nu_+),\
M(u)=N_1=m_d(\nu_+)=N(u).
\]

\medskip
\noindent\emph{Class \textup{(iv)}:}
For $\nu_-=\omega+\lambda>0$, we have
\[
u=(0,0,P^{(2c)}_{\nu_-,a}),\
N_{-1}=\frac{S_d}{2c}\nu_-^{1-d/2}=m_d(\nu_-),\
N_1=N_0=0.
\]
Hence
\[
N(u)=N_{-1}=m_d(\nu_-),\
M(u)=-N_{-1}=-m_d(\nu_-)=-N(u).
\]

\medskip
\noindent\emph{Class \textup{(v)}:}
For $\nu_\pm>0$ and independent centers $a_\pm\in\R^d$, then
$
u=(P^{(2c)}_{\nu_+,a_+},0,P^{(2c)}_{\nu_-,a_-}).
$
The changes of variables $y_\pm=\sqrt{\nu_\pm}(x-a_\pm)$ implies that
\begin{align*}
N_1
 &=\frac{\nu_+^{1-d/2}}{2c}\int_{\R^d}Q_d^2(y_+)\,\dd y_+
   =m_d(\nu_+),\ N_0=0,\\
N_{-1}
 &=\frac{\nu_-^{1-d/2}}{2c}\int_{\R^d}Q_d^2(y_-)\,\dd y_-
   =m_d(\nu_-).
\end{align*}
Thus
\begin{align*}
N(u)&=m_d(\nu_+)+m_d(\nu_-),\\
M(u)&=m_d(\nu_+)-m_d(\nu_-).
\end{align*}
In particular, the two occupied masses can be recovered separately:
\[
m_d(\nu_+)=\frac{N(u)+M(u)}{2},\
m_d(\nu_-)=\frac{N(u)-M(u)}{2}.
\]
These calculations give \eqref{eq:table}. For $u\equiv0$,
$N_1=N_0=N_{-1}=0$ and $(N(u),M(u))=(0,0)$.
\end{proof}

\begin{proof}[Proof of Theorem~\ref{thm:constraints2d}]
For $d=2$, from  \eqref{eq:masscale}, we have
\[
\|P^{(2c)}_{\nu,a}\|_2^2=C_2,\
\|P^{(c)}_{\nu,a}\|_2^2=2C_2,
\ \nu>0,\quad a\in\R^2.
\]
Write $N_j=\|u_j\|_2^2$. Then
\[
N=N_1+N_0+N_{-1},\ M=N_1-N_{-1}.
\]
We apply these identities to the five nonzero classes of
Theorem~\ref{The2}.

\medskip
\noindent\emph{Class \textup{(i)}:}
Let $q=P^{(2c)}_{\omega,a}$. The spinor is
\[
u=q\bigl(\cos^2\theta,\sqrt2\sin\theta\cos\theta,\sin^2\theta\bigr),
\
\lambda=0,\ 0<\theta<\frac{\pi}{2}.
\]
Since $\|q\|_2^2=C_2$,
\begin{align*}
N&=C_2\bigl(\cos^4\theta+2\sin^2\theta\cos^2\theta+\sin^4\theta\bigr)
  =C_2,\\
M&=C_2(\cos^4\theta-\sin^4\theta)
  =C_2\cos(2\theta).
\end{align*}
On $(0,\pi/2)$,
\[
\frac{\dd}{\dd\theta}\bigl(C_2\cos(2\theta)\bigr)
=-2C_2\sin(2\theta)<0.
\]
Thus
\[
|M|<C_2,\
\theta=\frac12\arccos\!\left(\frac{M}{C_2}\right).
\]
Conversely, this angle and any $(\omega,a)\in(0,\infty)\times\R^2$
give the prescribed pair $(C_2,M)$. The parameter map satisfies
\[
\Phi_2(\omega,\theta)=(C_2,C_2\cos(2\theta)),\
D\Phi_2(\omega,\theta)
=\begin{pmatrix}
0&0\\
0&-2C_2\sin(2\theta)
\end{pmatrix}.
\]
For a given spinor, $q=u_1+u_{-1}$ determines $\omega$ by
\eqref{eq:nu} and
$
\omega=\frac{\|\nabla q\|_2^2}{\|q\|_2^2}.
$

\medskip
\noindent\emph{Class \textup{(ii)}:}
For $(\omega,a)\in(0,\infty)\times\R^2$,
\[
u=(0,P^{(c)}_{\omega,a},0),\
(N_1,N_0,N_{-1})=(0,2C_2,0).
\]
Hence
\[
N=\|P^{(c)}_{\omega,a}\|_2^2=2C_2,\ M=0.
\]
The occupied equation is
\[
-\Delta u_0+\omega u_0=cu_0^3.
\]
Both outer equations are $0=0$, so $\lambda\in\R$ is arbitrary.

\medskip
\noindent\emph{Class \textup{(iii)}:}
For $u=(P^{(2c)}_{\nu_+,a},0,0)$,
\[
N_1=C_2,\ N_0=N_{-1}=0,
\]
which implies that $(N,M)=(C_2,C_2).$
Conversely, choose $\nu_+>0$, $\omega>0$, and $a\in\R^2$. Set
\[
\lambda=\omega-\nu_+,\
-\Delta P^{(2c)}_{\nu_+,a}
 +(\omega-\lambda)P^{(2c)}_{\nu_+,a}
 =2c\bigl(P^{(2c)}_{\nu_+,a}\bigr)^3.
\]
The unoccupied rate is $\nu_-=2\omega-\nu_+$, with no sign
condition from the minus equation.

\medskip
\noindent\emph{Class \textup{(iv)}:}
For $u=(0,0,P^{(2c)}_{\nu_-,a})$,
\[
N_{-1}=C_2,\ N_1=N_0=0,
\]
which implies that $(N,M)=(C_2,-C_2).$
Conversely, choose $\nu_->0$, $\omega>0$, and $a\in\R^2$. Set
\[
\lambda=\nu_--\omega,\
-\Delta P^{(2c)}_{\nu_-,a}
 +(\omega+\lambda)P^{(2c)}_{\nu_-,a}
 =2c\bigl(P^{(2c)}_{\nu_-,a}\bigr)^3.
\]
Here the unoccupied rate is $\nu_+=2\omega-\nu_-$.

\medskip
\noindent\emph{Class \textup{(v)}:}
For
\[
u=(P^{(2c)}_{\nu_+,a_+},0,P^{(2c)}_{\nu_-,a_-}),
\ \nu_+,\nu_->0,
\]
the two occupied masses satisfy
\[
N_1=\frac{S_2}{2c}\nu_+^0=C_2,\
N_{-1}=\frac{S_2}{2c}\nu_-^0=C_2.
\]
Thus
\[
N=C_2+C_2=2C_2,\ M=C_2-C_2=0.
\]
Conversely, choose $(\nu_+,\nu_-)\in(0,\infty)^2$ and
$(a_+,a_-)\in\R^2\times\R^2$. The multiplier equations and
their inverse are
\[
\begin{pmatrix}\nu_+\\\nu_-\end{pmatrix}
=\begin{pmatrix}1&-1\\1&1\end{pmatrix}
 \begin{pmatrix}\omega\\\lambda\end{pmatrix},
\
\begin{pmatrix}\omega\\\lambda\end{pmatrix}
=\frac12\begin{pmatrix}1&1\\-1&1\end{pmatrix}
 \begin{pmatrix}\nu_+\\\nu_-\end{pmatrix}.
\]
In particular,
\[
\omega=\frac{\nu_++\nu_-}{2}>0,\
\omega^2-\lambda^2=\nu_+\nu_->0.
\]
The constraint map is constant:
\[
\Psi_2(\nu_+,\nu_-)=(2C_2,0),\ D\Psi_2=0.
\]
At this pair, classes \textup{(ii)} and \textup{(v)} have population
vectors $(0,2C_2,0)$ and $(C_2,0,C_2)$, respectively.

\medskip
The rank-one class realizes the open segment $N=C_2$, $|M|<C_2$,
and the single-outer classes realize its two endpoints.
The middle-only and two-outer classes both realize $(2C_2,0)$.
Hence the image of the nonzero solutions is
\[
\{(N(u),M(u)):u\not\equiv0\}
=\{(C_2,M):|M|\le C_2\}\cup\{(2C_2,0)\},
\]
where the set on the left is taken over the solutions in the
theorem. Finally, $N=0$ forces $N_1=N_0=N_{-1}=0$, so
$u\equiv0$ and $M=0$.
\end{proof}

\begin{proof}[Proof of Theorem~\ref{thm:constraints3d}]
In dimension three, \eqref{eq:masscale} gives
\[
m_3(\nu)=\frac{C_3}{\sqrt{\nu}},\
m_3^{-1}(s)=\left(\frac{C_3}{s}\right)^2,\ s>0.
\]
Since the component masses are nonnegative,
\[
N-M=N_0+2N_{-1}\ge0,\
N+M=2N_1+N_0\ge0.
\]
Therefore every solution satisfies $|M|\le N$.

\medskip
\noindent\emph{Class \textup{(i):} Three-component rank-one support.}
By \eqref{eq:table},
\[
N=C_3\omega^{-1/2},\ M=N\cos(2\theta),\ \lambda=0.
\]
For $N>0$ and $|M|<N$, inversion gives
\begin{equation}\label{eq:inv3}
\omega=\left(\frac{C_3}{N}\right)^2,\
\theta=\frac12\arccos\!\left(\frac{M}{N}\right)\in(0,\pi/2),
\ \lambda=0.
\end{equation}
For any $a\in\R^3$, set $q=P^{(2c)}_{\omega,a}$ with this
frequency. Then $\|q\|_2^2=C_3/\sqrt{\omega}=N$, and
\[
(u_1,u_0,u_{-1})
=q\left(\frac{N+M}{2N},\,
        \frac{\sqrt{N^2-M^2}}{\sqrt2\,N},\,
        \frac{N-M}{2N}\right).
\]
Squaring the coefficients gives
\[
(N_1,N_0,N_{-1})
=\left(\frac{(N+M)^2}{4N},\,
        \frac{N^2-M^2}{2N},\,
        \frac{(N-M)^2}{4N}\right).
\]
In particular,
\begin{align*}
N_1+N_0+N_{-1}
 &=\frac{(N+M)^2+2(N^2-M^2)+(N-M)^2}{4N}=N,\\
N_1-N_{-1}
 &=\frac{(N+M)^2-(N-M)^2}{4N}=M.
\end{align*}

\medskip
\noindent\emph{Class \textup{(ii):} Middle-only support.}
For $u=(0,P^{(c)}_{\omega,a},0)$,
\[
M=0,\ N=\frac{S_3}{c\sqrt{\omega}}
=\frac{2C_3}{\sqrt{\omega}}.
\]
Thus, given $N>0$ and $M=0$,
\[
\omega=\left(\frac{2C_3}{N}\right)^2,\
(N_1,N_0,N_{-1})=(0,N,0).
\]
Every $(a,\lambda)\in\R^3\times\R$ gives the same constraint pair.

\medskip
\noindent\emph{Class \textup{(iii)}: Plus-only support.}
If $M=N>0$, then
\[
0=N-M=N_0+2N_{-1},
\]
which implies that $u_0=u_{-1}\equiv0,\ N_1=N.$
The remaining mass equation gives
$
N=\frac{C_3}{\sqrt{\nu_+}},
$
thus $\nu_+=\left(\frac{C_3}{N}\right)^2.$
Consequently,
\[
u=(P^{(2c)}_{\nu_+,a},0,0),\
\lambda=\omega-\left(\frac{C_3}{N}\right)^2,
\ \omega>0,\ a\in\R^3.
\]
For these choices, $N_1=N$ and $N_0=N_{-1}=0$, as required.

\medskip
\noindent\emph{Class \textup{(iv)}:}
If $M=-N<0$, then
\[
0=N+M=2N_1+N_0,
\]
which implies that $u_1=u_0\equiv0,\  N_{-1}=N.$
This time
\[
N=\frac{C_3}{\sqrt{\nu_-}},\
\nu_-=\left(\frac{C_3}{N}\right)^2,\
\lambda=\left(\frac{C_3}{N}\right)^2-\omega.
\]
Hence $u=(0,0,P^{(2c)}_{\nu_-,a})$ for arbitrary $\omega>0$ and
$a\in\R^3$, and its constraint pair is $(N,-N)$.

\medskip
\noindent\emph{Class \textup{(v)}: }
For $N>0$ and $|M|<N$,
\[
N=N_1+N_{-1},\ M=N_1-N_{-1},
\]
which implies that $N_{\pm1}=\frac{N\pm M}{2}>0.$
Using $N_{\pm1}=C_3/\sqrt{\nu_\pm}$ gives
\begin{equation}\label{eq:nu3}
\nu_\pm=\left(\frac{2C_3}{N\pm M}\right)^2.
\end{equation}
The multipliers are
\begin{align*}
\omega
 &=\frac{\nu_++\nu_-}{2}
  =\frac{4C_3^2(N^2+M^2)}{(N^2-M^2)^2},\\
\lambda
 &=\frac{\nu_--\nu_+}{2}
  =\frac{8C_3^2NM}{(N^2-M^2)^2}.
\end{align*}
In particular,
\[
\omega^2-\lambda^2=\nu_+\nu_->0,\
\operatorname{sgn}\lambda=\operatorname{sgn}M.
\]
For arbitrary $(a_+,a_-)\in\R^3\times\R^3$, the profile
\[
u=(P^{(2c)}_{\nu_+,a_+},0,P^{(2c)}_{\nu_-,a_-})
\]
has populations $((N+M)/2,0,(N-M)/2)$ and therefore realizes
$(N,M)$.

\medskip
Theorem~\ref{The2} exhausts the possible supports. Class
\textup{(i)} realizes every pair with $N>0$ and $|M|<N$, and
classes \textup{(iii)} and \textup{(iv)} realize the endpoints.
Thus the image over all allowed multipliers is
\[
\{(0,0)\}\cup\{(N,M):N>0,\ |M|\le N\}.
\]
The zero pair corresponds to $u\equiv0$.

For the rank-one map $\Phi_3$ and the two-outer map $\Psi_3$,
\[
\Phi_3(\omega,\theta)
=C_3\omega^{-1/2}(1,\cos(2\theta)),\
\Psi_3(\nu_+,\nu_-)
=C_3\bigl(\nu_+^{-1/2}+\nu_-^{-1/2},
          \nu_+^{-1/2}-\nu_-^{-1/2}\bigr).
\]
Their Jacobian matrices are
\[
D\Phi_3=
\begin{pmatrix}
-\frac{C_3}{2}\omega^{-3/2}&0\\[2pt]
-\frac{C_3}{2}\omega^{-3/2}\cos(2\theta)
  &-2C_3\omega^{-1/2}\sin(2\theta)
\end{pmatrix},
\
D\Psi_3=-\frac{C_3}{2}
\begin{pmatrix}
\nu_+^{-3/2}&\nu_-^{-3/2}\\
\nu_+^{-3/2}&-\nu_-^{-3/2}
\end{pmatrix}.
\]
Consequently,
\[
\det D\Phi_3=C_3^2\omega^{-2}\sin(2\theta)>0,\
\det D\Psi_3=-\frac{C_3^2}{2}(\nu_+\nu_-)^{-3/2}<0.
\]
Together with \eqref{eq:inv3} and \eqref{eq:nu3}, these formulas
give smooth bijections from the respective parameter domains
onto $\{(N,M):N>0,\ |M|<N\}$.

The population vectors distinguish the profiles at a fixed
constraint pair. For $|M|<N$, the rank-one profile has
$N_0=(N^2-M^2)/(2N)>0$, while the two-outer profile has $N_0=0$.
At $M=0$, the three population vectors are
\[
\left(\frac N4,\frac N2,\frac N4\right)
\ \text{in class \textup{(i)}},\
(0,N,0)
\ \text{in class \textup{(ii)}},\
\left(\frac N2,0,\frac N2\right)
\ \text{in class \textup{(v)}}.
\]
\end{proof}

\begin{proof}[Proof of Theorem~\ref{thm:outerconstraints}]
Assume $c_0>c_1>0$ and $\lambda=0$. Proposition~\ref{prop:scalar}
and Theorem~\ref{thm:outer} give the two families
\[
\begin{aligned}
u^{(0)}&=(P^{(c_0)}_{\omega,a},0,0)
          \ \text{with the occupied profile in component }0,\\[-2pt]
u^{(\pm)}&=(P^{(2c_0)}_{\omega,a},0,P^{(2c_0)}_{\omega,a}).
\end{aligned}
\]
Equivalently, in the order $(u_1,u_0,u_{-1})$, set
\[
P=P^{(2c_0)}_{\omega,a},\
u^{(0)}=(0,\sqrt2 P,0),\ u^{(\pm)}=(P,0,P).
\]
The converse follows from
\[
\begin{aligned}
&-\Delta(\sqrt2 P)+\omega\sqrt2 P
 =\sqrt2\,2c_0P^3=c_0(\sqrt2 P)^3,\\
&-\Delta P+\omega P
 =2c_0P^3=(c_0+c_1)P^3+(c_0-c_1)P^3.
\end{aligned}
\]
All equations for absent components are $0=0$. By
\eqref{eq:masscale}, both supports satisfy
\[
N=2\|P\|_2^2=\frac{S_d}{c_0}\omega^{1-d/2},\ M=0,
\]
with population vectors
\[
(N_1,N_0,N_{-1})
=\begin{cases}
(0,N,0), & u=u^{(0)},\\
(N/2,0,N/2), & u=u^{(\pm)}.
\end{cases}
\]
For dimensional two,
since $1-d/2=0$,
\[
N(\omega)=\frac{S_2}{c_0},\ M=0,\
\frac{\dd N}{\dd\omega}=0.
\]
Thus both families realize the single constraint pair
$(S_2/c_0,0)$ for every $\omega>0$. For dimensional three, in this case,
\[
N(\omega)=\frac{S_3}{c_0\sqrt{\omega}},\ M=0,\
\frac{\dd N}{\dd\omega}
=-\frac{S_3}{2c_0}\omega^{-3/2}<0.
\]
For each prescribed $N>0$, the mass equation has the unique solution
$
\omega=\left(\frac{S_3}{c_0N}\right)^2.
$
Hence both families realize every pair $(N,0)$ with $N>0$.

In either dimension, the center $a\in\R^d$ is arbitrary in both families.
\end{proof}
\section*{Acknowledgments}
This paper was completed when Maoding Zhen was visiting the Chinese University of Hong Kong. He is grateful to the members in the department of Mathematics at Chinese University of Hong Kong for their invitation and hospitality. The research of Juncheng Wei is partially supported by National R\&D Program of China (No. 2022YFA1005602) and Hong Kong General Research Fund "New frontiers in singular limits of nonlinear partial differential equation". Maoding Zhen was supported by Anhui Provincial Natural Science Foundation (No.2608085MA003).

\section*{Declaration of AI assistance}

During the preparation of this manuscript, the authors
used ChatGPT (OpenAI) to assist with language editing,
LaTeX typesetting, and the presentation and refinement
of mathematical arguments. The authors have carefully
reviewed and verified all mathematical statements,
proofs, and computations and take full responsibility
for the content of the manuscript.

\end{document}